\documentclass[12pt,reqno]{amsart}
\usepackage[a4paper,margin=2.5cm,top=2.5cm,bottom=2.5cm,centering,headheight=3ex,headsep=4ex,vcentering]{geometry}

\usepackage[T1]{fontenc}
\usepackage{amsmath,amssymb,amsthm,mathtools}
\usepackage{lmodern}
\usepackage{fouriernc}
\usepackage{microtype}
\usepackage{orcidlink}

\theoremstyle{plain}
\newtheorem{theorem}{Theorem}[section]
\newtheorem{lemma}[theorem]{Lemma}
\newtheorem{corollary}[theorem]{Corollary}
\newtheorem{conjecture}[theorem]{Conjecture}
\theoremstyle{remark}
\newtheorem{remark}[theorem]{Remark}

\numberwithin{equation}{section}

\newcommand{\PP}{\overline{P}}
\newcommand{\A}{\overline{A}}
\newcommand{\Z}{\mathbb{Z}}
\newcommand{\QR}{\mathcal{Q}}
\newcommand{\legendre}[2]{\Bigl(\frac{#1}{#2}\Bigr)}

\begin{document}

\title[Two-parameter restricted overpartitions]
{Two-Parameter Restricted Overpartitions and their Arithmetic Properties}

\author[A. M. Alanazi]{Abdulaziz M. Alanazi\,\orcidlink{0000-0002-7909-2539}}
\address[A. M. Alanazi]{Department of Mathematics, Faculty of Sciences, University of Tabuk, P.O.Box 741, Tabuk 71491, Saudi Arabia}
\email{am.alenezi@ut.edu.sa}

\author[M. P. Saikia]{Manjil P. Saikia\,\orcidlink{0000-0002-2997-6731}}
\address[M. P. Saikia]{Mathematical and Physical Sciences Division, School of Arts and Sciences, Ahmedabad University, Navrangpura, Ahmedabad 380009, India}
\email{manjil.saikia@ahduni.edu.in}

\date{}
\subjclass[2020]{11P81, 11P83, 05A17}
\keywords{Overpartitions, congruences, generating functions, dissections, theta functions}

\begin{abstract}
We study two families of $\ell$-regular overpartitions.  In the first family
the overlined parts are also required to be $\mu$-regular, and in the second
family the nonoverlined parts are required to be $\mu$-regular.  We find the
generating functions of the corresponding counting functions
$\PP_{\ell,\mu}(n)$ and $B_{\ell,\mu}(n)$, and we prove a number of
congruences satisfied by these functions modulo $2$, $3$, $4$, $5$, $7$, $8$,
$12$, $13$, and $16$, including several infinite families.  All of our proofs
are elementary, relying on classical $q$-series manipulations and dissection
formulas.
\end{abstract}
\maketitle

\section{Introduction}\label{sec:intro}

An \emph{overpartition} of a nonnegative integer $n$ is a partition of $n$ in
which the first occurrence of each distinct part may be overlined.  If
$\overline{p}(n)$ denotes the number of overpartitions of $n$, then
\[
 \sum_{n\geq0}\overline{p}(n)q^n=\prod_{j\geq1}\frac{1+q^j}{1-q^j}.
\]
Overpartitions were studied systematically by Corteel and Lovejoy
\cite{CorteelLovejoy}.  Since then, a great deal of attention has been paid
to overpartitions in which divisibility conditions are imposed on all of the
parts, on the overlined parts only, or on the nonoverlined parts only.  We
briefly recall three such families, since the functions studied in this paper
are built from them.

First, an overpartition is called \emph{$\ell$-regular} if none of its parts
is divisible by $\ell$.  The number of $\ell$-regular overpartitions of $n$
is denoted by $\A_\ell(n)$.  This function arose in the work of Lovejoy
\cite{Lovejoy}, and its arithmetic properties were studied by Shen
\cite{Shen}, by Alanazi, Munagi, and Sellers \cite{AlanaziMunagiSellers},
and by many others.  Second, Munagi and Sellers \cite{MunagiSellers}
considered the overpartitions in which only the overlined parts are required
to be $\mu$-regular; congruences for the corresponding counting function were
obtained in \cite{MunagiSellers,ShivannaChandrappa,BuragohainSaikia}.  Third,
Alanazi, Alenazi, Keith, and Munagi \cite{AlanaziAlenaziKeithMunagi}
considered the overpartitions in which only the nonoverlined parts are
required to be $\mu$-regular.  The counting function in this case is usually
denoted by $\overline{R^*_\mu}(n)$, and it has been the subject of several
recent papers
\cite{SellersRegularNonoverlined,SaikiaPaksok,NathSaikiaSellers,PaudelSellersWangDML}.
More recently, overpartitions in which no part is divisible by either of two
integers $\ell$ and $\mu$ have been studied in
\cite{NadjiAhmiaRamirez,AlanaziMunagiSaikia,PaudelSellersWang}, and further
congruences for these functions were obtained in
\cite{GhoshalJana,MeherBhowmick,AnakhaV,AlanaziSaikia}.

The goal of this paper is to combine the first of these restrictions with
each of the other two.  Throughout, $\ell$ and $\mu$ denote relatively prime
integers with $\ell,\mu\geq2$.  We let $\PP_{\ell,\mu}(n)$ denote the number
of $\ell$-regular overpartitions of $n$ in which no overlined part is
divisible by $\mu$, and we let $B_{\ell,\mu}(n)$ denote the number of
$\ell$-regular overpartitions of $n$ in which no nonoverlined part is
divisible by $\mu$.  For example, $\PP_{3,2}(4)=6$, the relevant
overpartitions being
\[
 4,\quad 2+2,\quad 2+1+1,\quad 2+\overline{1}+1,\quad 1+1+1+1,\quad
 \overline{1}+1+1+1,
\]
while $B_{3,2}(4)=5$, the relevant overpartitions being
\[
 \overline{4},\quad \overline{2}+1+1,\quad \overline{2}+\overline{1}+1,\quad
 1+1+1+1,\quad \overline{1}+1+1+1.
\]
Note that the overpartitions counted by both $\PP_{\ell,\mu}(n)$ and
$B_{\ell,\mu}(n)$ are exactly the overpartitions with no part divisible by
$\ell$ or $\mu$ which were studied in
\cite{NadjiAhmiaRamirez,AlanaziMunagiSaikia,PaudelSellersWang}.

Throughout this paper we use the notation
\[
 f_k:=(q^k;q^k)_\infty=\prod_{j\geq1}(1-q^{kj}).
\]
It is straightforward to see that the generating functions for the two
functions defined above are given by
\begin{align}
 \sum_{n\geq0}\PP_{\ell,\mu}(n)q^n
 &=\frac{f_2f_\ell^2f_\mu f_{2\ell\mu}}
        {f_1^2f_{2\ell}f_{2\mu}f_{\ell\mu}},\label{eq:P-gf}\\
 \sum_{n\geq0}B_{\ell,\mu}(n)q^n
 &=\frac{f_2f_\ell^2f_\mu}{f_1^2f_{2\ell}f_{\ell\mu}}.\label{eq:B-gf}
\end{align}

Since the generating function for $\ell$-regular overpartitions is
\begin{equation}\label{eq:A-gf}
 \sum_{n\geq0}\A_\ell(n)q^n=\frac{f_2f_\ell^2}{f_1^2f_{2\ell}},
\end{equation}
the identities \eqref{eq:P-gf} and \eqref{eq:B-gf} can be restated in the form
\begin{equation}\label{eq:factor}
 \sum_{n\geq0}\PP_{\ell,\mu}(n)q^n
 =\frac{f_\mu f_{2\ell\mu}}{f_{2\mu}f_{\ell\mu}}
  \sum_{n\geq0}\A_\ell(n)q^n,
 \qquad
 \sum_{n\geq0}B_{\ell,\mu}(n)q^n
 =\frac{f_\mu}{f_{\ell\mu}}\sum_{n\geq0}\A_\ell(n)q^n .
\end{equation}
In both cases the factor multiplying the generating function for
$\A_\ell(n)$ is a power series in $q^\mu$.  This simple observation is used
repeatedly below.

Before stating our congruences, we mention that a few special cases of our
two functions have appeared in the literature under other names.  For odd
$\ell$, the function $B_{\ell,2}(n)$ coincides with the function
$\overline{C}^{\,\ell}_{4,1}(n)$ of Mahadeva Naika and Shivaprasada Nayaka
\cite{MahadevaNaikaNayaka}, which counts Andrews' singular overpartitions
\cite{Andrews} without multiples of $\ell$; indeed, it follows from
\eqref{eq:B-gf} that the two functions have the same generating function.
Similarly, $B_{5,2}(n)$ is the number of bipartitions of $n$ into distinct
$5$-regular parts studied by Prasad and Prasad \cite{Prasad}, $\PP_{5,2}(n)$
is the function $a_5(n)$ of Mahadeva Naika and Harishkumar
\cite{NaikaHarish}, and $\PP_{2,3}(n)$ is the case $\delta=6$, $i=1$ of the
function $\overline{CO}_{\delta,i}(n)$ of Mahadeva Naika and Shivaprasada
Nayaka \cite{NaikaOdd}, which counts the overpartitions of $n$ into odd parts
in which no part is divisible by $\delta$ and only parts congruent to $\pm i$
modulo $\delta$ may be overlined.  (For even $\delta$, the product formula
\cite[Eq.~(1.15)]{NaikaOdd} does not agree with this definition; the
generating function of $\PP_{2,3}(n)$ is \eqref{eq:P-gf} with
$(\ell,\mu)=(2,3)$.)  The congruences proved in \cite{NaikaOdd} concern only
the case $\delta=3$, $i=1$; note that $\overline{CO}_{3,1}(n)$ counts the
overpartitions of $n$ with no part divisible by $2$ or $3$.  The congruences
proved in \cite{Prasad,NaikaHarish} are congruences modulo powers of $2$,
and so are the many congruences for $B_{3,2}(n)$ and $B_{5,2}(n)$ in
\cite{MahadevaNaikaNayaka}.

We now state our results.  Let $p_\ell(n)$ denote the number of partitions of
$n$ into parts not divisible by $\ell$, and let $d_\ell(n)$ denote the number
of partitions of $n$ into distinct parts not divisible by $\ell$.

\begin{theorem}\label{thm:parity}
If $\mu\nmid n$, then $\PP_{\ell,\mu}(n)$ and $B_{\ell,\mu}(n)$ are both
even.  Moreover, for all $n\geq0$, we have
\[
 \PP_{\ell,\mu}(\mu n)\equiv p_\ell(n)\pmod2
 \qquad\text{and}\qquad
 B_{\ell,\mu}(\mu n)\equiv d_\ell(n)\pmod2.
\]
\end{theorem}

For a positive integer $m$, let $\QR_m:=\{x^2 \bmod m : x\in\Z\}$ be the set
of squares modulo $m$, and let $\ell\QR_m:=\{\ell x^2\bmod m:x\in\Z\}$.

\begin{theorem}\label{thm:mod4}
Let $r$ be an integer with $1\leq r<\mu$ such that
$r\notin\QR_\mu\cup\ell\QR_\mu$.  Then, for all $n\geq0$, we have
\[
 \PP_{\ell,\mu}(\mu n+r)\equiv B_{\ell,\mu}(\mu n+r)\equiv0\pmod4.
\]
\end{theorem}

In the following corollary, we single out an infinite collection of
congruences which follow from Theorem \ref{thm:mod4}.

\begin{corollary}\label{cor:mod4-prime}
Let $p$ be an odd prime, let $a\geq1$, and suppose that $\legendre{\ell}{p}=1$.
If $1\leq r<p^a$ and $\legendre{r}{p}=-1$, then, for all $n\geq0$, we have
\[
 \PP_{\ell,p^a}(p^an+r)\equiv B_{\ell,p^a}(p^an+r)\equiv0\pmod4.
\]
\end{corollary}

For an odd prime $p$ and a nonzero integer $n$, we write $v_p(n)$ for the
exponent of the highest power of $p$ dividing $n$.  Our next theorem gives
congruences modulo $8$ and $16$.

\begin{theorem}\label{thm:mod8}
Let $p$ be an odd prime with $p\nmid\ell$ and $\legendre{-\ell}{p}=-1$.
\begin{enumerate}
\item[(a)] If $n\geq1$ and $v_p(n)$ is odd, then $\A_\ell(n)\equiv0\pmod8$.
If, in addition, $p\equiv7\pmod8$, then $\A_\ell(n)\equiv0\pmod{16}$.
\item[(b)] Suppose that $p\mid\mu$, and let $r$ be an integer with
$1\leq r<\mu$ such that $v_p(r)$ is odd and $v_p(r)<v_p(\mu)$.  Then, for all
$n\geq0$, we have
\[
 \PP_{\ell,\mu}(\mu n+r)\equiv B_{\ell,\mu}(\mu n+r)\equiv0\pmod8.
\]
If, in addition, $p\equiv7\pmod8$, then these congruences hold modulo $16$.
\end{enumerate}
\end{theorem}

\begin{corollary}\label{cor:examples}
For all $n\geq0$, we have
\[
 \PP_{\ell,\mu}(\mu n+r)\equiv B_{\ell,\mu}(\mu n+r)\equiv0\pmod4
\]
for $(\ell,\mu,r)\in\{(3,4,2),(4,3,2),(2,9,3),(2,9,6),(5,4,2)\}$,
\[
 \PP_{\ell,\mu}(\mu n+r)\equiv B_{\ell,\mu}(\mu n+r)\equiv0\pmod8
\]
for $(\ell,\mu,r)\in\{(4,9,3),(4,9,6),(5,4,3)\}$, and
\[
 \PP_{2,49}(49n+7s)\equiv B_{2,49}(49n+7s)\equiv0\pmod{16}
\]
for $1\leq s\leq6$.
\end{corollary}

Theorem \ref{thm:mod4} does not apply to the progression $4n+3$ when
$(\ell,\mu)=(3,2)$.  Nevertheless, we have
\begin{equation}\label{eq:B32}
 B_{3,2}(4n+3)\equiv0\pmod4\qquad\text{for all }n\geq0.
\end{equation}
In view of the identity
$B_{3,2}(n)=\overline{C}^{\,3}_{4,1}(n)$ mentioned above, \eqref{eq:B32} is
due to Mahadeva Naika and Shivaprasada Nayaka
\cite[Theorem 4.1]{MahadevaNaikaNayaka}.  We give a short proof of
\eqref{eq:B32} in Section \ref{sec:two}.

We now turn to congruences modulo $3$.

\begin{theorem}\label{thm:mod3}
For all $n\geq0$, we have
\begin{align}
 \PP_{2,3}(9n+7)&\equiv0\pmod3,\label{eq:P23}\\
 B_{2,3}(9n+5)&\equiv0\pmod3,\label{eq:B23}\\
 \PP_{4,3}(9n+6)&\equiv0\pmod3,\label{eq:P43}\\
 \PP_{4,9}(27n+18)&\equiv0\pmod3,\label{eq:P49}\\
 B_{4,9}(27n+9)&\equiv0\pmod3,\label{eq:B49}\\
 \PP_{8,3}(9n+4)&\equiv0\pmod3,\label{eq:P83}\\
 \PP_{8,9}(27n+12)&\equiv0\pmod3.\label{eq:P89}
\end{align}
\end{theorem}

When $\ell=2$, the function $\A_2(n)$ counts the overpartitions of $n$ into
odd parts, and Hirschhorn and Sellers \cite[Theorem 1.3]{HSOdd} proved that,
for all $\alpha\geq0$ and $n\geq0$,
\begin{equation}\label{eq:HS}
 \A_2\bigl(9^\alpha(9n+6)\bigr)\equiv0\pmod{12}
 \qquad\text{and}\qquad
 \A_2\bigl(9^\alpha(27n+9)\bigr)\equiv0\pmod{6}.
\end{equation}
Thanks to \eqref{eq:factor}, these congruences are inherited by our two
functions for suitable values of $\mu$.

\begin{theorem}\label{thm:3family}
Let $j\geq1$, and let $\mu$ be an odd integer which is divisible by
$3^{j+1}$.  For all $n\geq0$, we have
\begin{align*}
 \PP_{2,\mu}\bigl(3^j(3n+2)\bigr)\equiv B_{2,\mu}\bigl(3^j(3n+2)\bigr)
 &\equiv0\pmod{12}&&\text{if $j$ is odd,}\\
 \PP_{2,\mu}\bigl(3^j(3n+1)\bigr)\equiv B_{2,\mu}\bigl(3^j(3n+1)\bigr)
 &\equiv0\pmod{6}&&\text{if $j$ is even.}
\end{align*}
\end{theorem}

Next, we consider congruences modulo $5$.

\begin{theorem}\label{thm:mod5}
For all $n\geq0$, we have
\begin{align}
 B_{5,2}(25n+r)&\equiv0\pmod5\qquad\text{for }r\in\{12,17,22\},
 \label{eq:B52}\\
 \PP_{5,2}(25n+8)&\equiv0\pmod5.\label{eq:P52}
\end{align}
\end{theorem}

The generating function dissections which we obtain in the course of proving
Theorem \ref{thm:mod5} also lead to the following infinite families of
congruences.

\begin{theorem}\label{thm:5families}
Let $\alpha\geq0$ and $n\geq0$ be integers, let $p$ be a prime, and let $j$ be an
integer with $1\leq j\leq p-1$.
\begin{enumerate}
\item[(a)] If $p\geq7$ and $\legendre{-15}{p}=-1$, then
\[
 B_{5,2}\Bigl(5p^{2\alpha+1}(pn+j)+\frac{5p^{2\alpha+2}+1}{3}\Bigr)
 \equiv0\pmod5.
\]
\item[(b)] If $p\geq5$ and $p\equiv2\pmod3$, then
\[
 \PP_{5,2}\Bigl(20p^{2\alpha+1}(pn+j)+\frac{10p^{2\alpha+2}-1}{3}\Bigr)
 \equiv0\pmod5.
\]
\end{enumerate}
\end{theorem}

Finally, we prove the following results modulo $7$ and $13$.

\begin{theorem}\label{thm:mod7}
For all $n\geq0$, we have
\[
 \PP_{7,4}(28n+27)\equiv0\pmod7.
\]
\end{theorem}

\begin{theorem}\label{thm:mod13}
\begin{enumerate}
\item[(a)] For all $a\geq2$ and all $n\geq0$, we have
\[
 \PP_{13,2^a}\bigl(2^{a-1}(2n+1)\bigr)\equiv
 \bigl(7-6^{a-1}\bigr)\,\PP_{13,4}(4n+2)\pmod{13}.
\]
\item[(b)] Let $h\geq1$ be an integer with $h\equiv7\pmod{12}$.  Then, for all
$n\geq0$, we have $\A_{13}\bigl(2^h(2n+1)\bigr)\equiv0\pmod{13}$.
Consequently, if $2^{h+1}\mid\mu$, then, for all $n\geq0$,
\[
 \PP_{13,\mu}\bigl(2^h(2n+1)\bigr)\equiv
 B_{13,\mu}\bigl(2^h(2n+1)\bigr)\equiv0\pmod{13}.
\]
\end{enumerate}
\end{theorem}

The case $h=7$ of the first assertion of Theorem \ref{thm:mod13}(b), namely
$\A_{13}(256n+128)\equiv0\pmod{13}$, was proved by Jindal and Meher
\cite[Theorem 3, Eq.~(1.13)]{JindalMeher} by means of the algorithm of Radu
\cite{Radu2009}; Theorem \ref{thm:mod13}(b) extends it to all
$h\equiv7\pmod{12}$ and gives an elementary proof.  In the same theorem,
Jindal and Meher \cite[Theorem 3, Eqs.~(1.11) and (1.12)]{JindalMeher} also
proved that $\A_{13}(54n+18)\equiv\A_{13}(54n+36)\equiv0\pmod{13}$ for all
$n\geq0$.  Thanks to \eqref{eq:factor}, these congruences are inherited by
our two functions.

\begin{corollary}\label{cor:mod13-54}
Let $\mu$ be divisible by $54$.  For all $n\geq0$ and $r\in\{18,36\}$, we
have
\[
 \PP_{13,\mu}(54n+r)\equiv B_{13,\mu}(54n+r)\equiv0\pmod{13}.
\]
\end{corollary}

This paper is organized as follows.  In Section \ref{sec:prelim} we collect
the tools which we need, most of which are classical dissection formulas.  In
Section \ref{sec:two} we prove Theorems \ref{thm:parity}--\ref{thm:mod8},
Corollaries \ref{cor:mod4-prime} and \ref{cor:examples}, and the congruence
\eqref{eq:B32}.  Section \ref{sec:three} is devoted to the proofs of Theorems
\ref{thm:mod3} and \ref{thm:3family}, Section \ref{sec:five} to the proofs of
Theorems \ref{thm:mod5} and \ref{thm:5families}, and Section
\ref{sec:seven} to the proofs of Theorems \ref{thm:mod7} and
\ref{thm:mod13} and Corollary \ref{cor:mod13-54}.  We close in Section \ref{sec:remarks} with a list of
further congruences for which elementary proofs are still lacking, and with
two conjectures.

\subsection*{AI disclosure}
OpenAI Codex
assisted with the literature search and the formulation
of conjectures stated in Section \ref{sec:remarks}. Claude (Anthropic) was used to restructure and rewrite the
manuscript in its present form. In the course of this, it supplied Lemmas \ref{lem:mod3theta}--\ref{lem:T} and the
resulting proofs of Theorem \ref{thm:mod3} for $\ell=4$ and $\ell=8$, and the
residue class argument in the proof of Theorem \ref{thm:mod7}.

The authors take full responsibility for the contents of this paper.

\section{Preliminaries}\label{sec:prelim}

We begin with a congruence which follows immediately from the binomial
theorem and which we use, usually without comment, throughout the paper.

\begin{lemma}\label{lem:binomial}
For every prime $p$ and every positive integer $k$, we have
\[
 f_k^p\equiv f_{pk}\pmod p .
\]
\end{lemma}

The next lemma allows us to move congruences between the three functions
appearing in \eqref{eq:factor}.

\begin{lemma}\label{lem:transfer}
Let $m$ be a positive integer, and let $G(q)$ be a power series with integer
coefficients and constant term $1$.  Suppose that
\[
 \sum_{n\geq0}a(n)q^n=G(q^m)\sum_{n\geq0}b(n)q^n ,
\]
where $a(n)$ and $b(n)$ are integers.  Then, for every integer $r$ with
$0\leq r<m$, we have
\begin{equation}\label{eq:transfer}
 \sum_{n\geq0}a(mn+r)q^n=G(q)\sum_{n\geq0}b(mn+r)q^n .
\end{equation}
In particular, for every positive integer $u$, we have
$a(mn+r)\equiv0\pmod u$ for all $n\geq0$ if and only if
$b(mn+r)\equiv0\pmod u$ for all $n\geq0$.
\end{lemma}

\begin{proof}
Since $G(q^m)$ contains only powers of $q^m$, extracting the terms in which
the exponent of $q$ is congruent to $r$ modulo $m$, dividing by $q^r$, and
replacing $q^m$ by $q$ gives \eqref{eq:transfer}. 
\end{proof}

We require Ramanujan's theta functions
\[
 \varphi(q):=\sum_{n=-\infty}^{\infty}q^{n^2},
 \qquad
 \psi(q):=\sum_{n=0}^{\infty}q^{n(n+1)/2},
 \qquad
 \Omega(q):=\sum_{n=-\infty}^{\infty}q^{3n^2+2n}.
\]

\begin{lemma}\label{lem:theta}
We have
\begin{gather}
 \varphi(q)=\frac{f_2^5}{f_1^2f_4^2},\qquad
 \varphi(-q)=\frac{f_1^2}{f_2},\qquad
 \psi(q)=\frac{f_2^2}{f_1},\qquad
 \psi(-q)=\frac{f_1f_4}{f_2},\label{eq:theta-prod}\\
 \Omega(q)=\frac{f_2^2f_3f_{12}}{f_1f_4f_6},\qquad
 \Omega(-q)=\frac{f_1f_6^2}{f_2f_3},\label{eq:Omega-prod}\\
 \varphi(q)\varphi(-q)=\varphi(-q^2)^2,\qquad
 \varphi(q)^2+\varphi(-q)^2=2\varphi(q^2)^2,\label{eq:phi-rel}\\
 \psi(q)^2=\varphi(q)\psi(q^2),\qquad
 \varphi(q)^4-\varphi(-q)^4=16q\psi(q^2)^4,\label{eq:psi-rel}\\
 \varphi(-q)=\varphi(q^4)-2q\psi(q^8).\label{eq:phi-4diss}
\end{gather}
\end{lemma}

\begin{proof}
The product representations \eqref{eq:theta-prod} and \eqref{eq:Omega-prod}
are consequences of Jacobi's triple product identity
\cite[Eq.~(1.1.1)]{HirschhornBook}.  For \eqref{eq:theta-prod}, see
\cite[p.~36, Entry 22]{BerndtIII} and \cite[Eqs.~(1.5.6)--(1.5.9)]{HirschhornBook}.
For \eqref{eq:Omega-prod}, note that Jacobi's triple product identity gives
$\Omega(-q)=(q;q^6)_\infty(q^5;q^6)_\infty(q^6;q^6)_\infty
=f_1f_6^2/(f_2f_3)$, and replacing $q$ by $-q$ gives the formula for
$\Omega(q)$.  The identities \eqref{eq:phi-rel}--\eqref{eq:phi-4diss} can be
found in \cite[p.~40, Entry 25]{BerndtIII}; see also
\cite[Eqs.~(1.5.13), (1.5.14), and (1.9.4)]{HirschhornBook}.
\end{proof}

\begin{lemma}\label{lem:3diss}
We have
\begin{align}
 \varphi(q)&=\varphi(q^9)+2q\,\Omega(q^3),\label{eq:phi-3diss}\\
 \varphi(-q)&=\varphi(-q^9)-2q\,\Omega(-q^3),\label{eq:phim-3diss}\\
 \psi(q)&=\frac{f_6f_9^2}{f_3f_{18}}+q\frac{f_{18}^2}{f_9},\label{eq:psi-3diss}\\
 \psi(-q)&=\frac{f_3f_{12}f_{18}^5}{f_6^2f_9^2f_{36}^2}
          -q\frac{f_9f_{36}}{f_{18}},\label{eq:psim-3diss}\\
 f_1f_2&=\frac{f_6f_9^4}{f_3f_{18}^2}-qf_9f_{18}
          -2q^2\frac{f_3f_{18}^4}{f_6f_9^2},\label{eq:f1f2-3diss}\\
 \frac{f_1}{f_4}&=\frac{f_6f_9f_{18}}{f_{12}^3}
          -q\frac{f_3f_{18}^4}{f_9^2f_{12}^3}
          -q^2\frac{f_6^2f_9f_{36}^3}{f_{12}^4f_{18}^2}.\label{eq:f1f4-3diss}
\end{align}
\end{lemma}

\begin{proof}
The dissections \eqref{eq:phi-3diss} and \eqref{eq:psi-3diss} are
\cite[p.~49, Corollary]{BerndtIII}.  Replacing $q$ by $-q$ in
\eqref{eq:phi-3diss} and \eqref{eq:psi-3diss} gives \eqref{eq:phim-3diss}
and \eqref{eq:psim-3diss}; see also \cite[Eqs.~(14.3.2) and
(14.3.3)]{HirschhornBook}, where \eqref{eq:phim-3diss} and
\eqref{eq:psi-3diss} appear in product form.  Identity
\eqref{eq:f1f2-3diss} is \cite[Eq.~(14.3.1)]{HirschhornBook}, written in
product form.
Finally, \eqref{eq:f1f4-3diss} is \cite[Lemma 5.1]{DasMaitySaikia}.
\end{proof}

\begin{lemma}\label{lem:2diss}
We have
\[
 \frac{f_3^3}{f_1}=\frac{f_4^3f_6^2}{f_2^2f_{12}}+q\frac{f_{12}^3}{f_4}.
\]
\end{lemma}

\begin{proof}
See \cite{HGB} or \cite[Eq.~(22.1.14)]{HirschhornBook}, which is proved in
\cite[Section 22.6]{HirschhornBook}.
\end{proof}

\begin{lemma}\label{lem:sums}
We have
\begin{align}
 f_1&=\sum_{n=-\infty}^{\infty}(-1)^nq^{n(3n-1)/2},\label{eq:euler}\\
 f_1^3&=\sum_{n=0}^{\infty}(-1)^n(2n+1)q^{n(n+1)/2},\label{eq:jacobi}\\
 \frac{f_1^5}{f_2^2}&=\sum_{n=-\infty}^{\infty}(6n+1)q^{n(3n+1)/2},
 \label{eq:w1}\\
 \frac{f_1^2f_4^2}{f_2}&=\sum_{n=-\infty}^{\infty}(3n+1)q^{3n^2+2n}.
 \label{eq:w2}
\end{align}
\end{lemma}

\begin{proof}
Identity \eqref{eq:euler} is Euler's pentagonal number theorem and
\eqref{eq:jacobi} is Jacobi's identity; see
\cite[Eqs.~(1.6.1) and (1.7.1)]{HirschhornBook}.  Identities \eqref{eq:w1}
and \eqref{eq:w2} are \cite[Eqs.~(10.7.3) and (10.7.6)]{HirschhornBook}.
\end{proof}

For the $5$-dissections in Section \ref{sec:five} we need the
Rogers--Ramanujan continued fraction in the form
\[
 R(q):=\frac{(q;q^5)_\infty(q^4;q^5)_\infty}{(q^2;q^5)_\infty(q^3;q^5)_\infty}.
\]

\begin{lemma}\label{lem:RR}
We have
\begin{equation}\label{eq:f1-5diss}
 f_1=f_{25}\Bigl(\frac{1}{R(q^5)}-q-q^2R(q^5)\Bigr).
\end{equation}
Moreover, if $x:=1/R(q)$, $y:=1/R(q^2)$, and
\[
 K:=\frac{f_2f_5^5}{f_1f_{10}^5},
\]
then
\begin{gather}
 \frac{x^2}{y}-\frac{y}{x^2}=\frac{4q}{K},\qquad
 x^3y+\frac{q^2}{x^3y}=K+2q+\frac{4q^2}{K},\label{eq:BB1}\\
 K-4q=\frac{f_1^3f_5}{f_2f_{10}^3},\qquad
 K+q=\frac{f_2^4f_5^2}{f_1^2f_{10}^4}.\label{eq:BB2}
\end{gather}
\end{lemma}

\begin{proof}
For \eqref{eq:f1-5diss}, see \cite[Eq.~(8.1.1)]{HirschhornBook}.  The
identities \eqref{eq:BB1} and \eqref{eq:BB2} are due to Baruah and Begum
\cite{BaruahBegum}.
\end{proof}

We also need three results on representations of integers by quadratic
forms.  The first of these is elementary.

\begin{lemma}\label{lem:binary}
Let $p$ be an odd prime, and let $A$ and $B$ be positive integers which are
not divisible by $p$ and which satisfy $\legendre{-AB}{p}=-1$.  If $x$ and
$y$ are integers, not both zero, then $v_p(Ax^2+By^2)$ is even.
\end{lemma}

\begin{proof}
Let $p^e$ be the highest power of $p$ dividing both $x$ and $y$, and write
$x=p^ex_1$ and $y=p^ey_1$.  Then $Ax^2+By^2=p^{2e}(Ax_1^2+By_1^2)$, and at
least one of $x_1$ and $y_1$ is not divisible by $p$.  If $p$ divided
$Ax_1^2+By_1^2$, then neither $x_1$ nor $y_1$ would be divisible by $p$, and
$-AB\equiv(Ax_1y_1^{-1})^2\pmod p$ would be a square modulo $p$, contrary to
our hypothesis.  Hence $v_p(Ax^2+By^2)=2e$.
\end{proof}

\begin{lemma}\label{lem:squares}
Let $r_k(n)$ denote the number of representations of $n$ as a sum of $k$
squares of integers, so that $\varphi(q)^k=\sum_{n\geq0}r_k(n)q^n$, and let
$\sigma_k(n)$ denote the sum of the $k$th powers of the positive divisors of
$n$, with $\sigma_k(n):=0$ if $n$ is not a positive integer.
\begin{enumerate}
\item[(a)] For all $n\geq1$, we have
$r_4(n)=8\sum_{d\mid n,\ 4\nmid d}d$.
\item[(b)] For every positive even integer $n$, we have
$r_{12}(n)=8\sigma_5(n)-512\sigma_5(n/4)$.
\end{enumerate}
\end{lemma}

\begin{proof}
Part (a) is Jacobi's four squares theorem
\cite[Theorem 3.3.1]{BerndtSpirit}; see also \cite[Eq.~(2.1.2)]{HirschhornBook}.
Part (b) is a special case of a formula
of Liouville for which an elementary proof was given by Huard and Williams
\cite{HW}.
\end{proof}

The remaining results of this section are congruences and identities for
theta functions which are tailored to our proofs modulo $3$.

\begin{lemma}\label{lem:mod3theta}
We have
\begin{align}
 \varphi(q)^4+\varphi(-q)^4&\equiv2\pmod3,\label{eq:jac3}\\
 \varphi(-q)^8+q^2\psi(-q^2)^8
 &\equiv\varphi(-q)^2\varphi(q^2)^2\pmod3,\label{eq:L1}\\
 \varphi(-q^4)^8-q\,\varphi(-q)^4\psi(q^2)^4
 &\equiv\varphi(-q)^2\varphi(q^2)^2\pmod3.\label{eq:L2}
\end{align}
\end{lemma}

\begin{proof}
We have
$\varphi(q)^4+\varphi(-q)^4=2\sum_{n\geq0}r_4(2n)q^{2n}$.  If $n$ is a
positive even integer, write $n=2^km$ with $k\geq1$ and $m$ odd.  The
divisors $d$ of $n$ with $4\nmid d$ are the numbers $d'$ and $2d'$ with
$d'\mid m$, so Lemma \ref{lem:squares}(a) gives
$r_4(n)=8(\sigma_1(m)+2\sigma_1(m))=24\sigma_1(m)\equiv0\pmod3$.  This
proves \eqref{eq:jac3}.

To prove the other two congruences, write $s:=\varphi(q)$ and
$t:=\varphi(-q)$.  By \eqref{eq:phi-rel}, \eqref{eq:psi-rel}, and
\eqref{eq:jac3}, we have, modulo $3$,
\begin{equation}\label{eq:st}
 s^4+t^4\equiv-1,\qquad
 \varphi(-q^2)^2=st,\qquad
 \varphi(q^2)^2\equiv-(s^2+t^2),\qquad
 q\psi(q^2)^4\equiv s^4-t^4 .
\end{equation}
Consequently,
\begin{equation}\label{eq:phi2-4}
 \varphi(q^2)^4\equiv(s^2+t^2)^2=s^4+t^4+2s^2t^2\equiv2s^2t^2-1\pmod3 .
\end{equation}
Replacing $q$ by $q^2$ in the last relation of \eqref{eq:psi-rel} and using
\eqref{eq:st} and \eqref{eq:phi2-4}, we find that
\[
 q^2\psi(q^4)^4\equiv\varphi(q^2)^4-\varphi(-q^2)^4
 \equiv(2s^2t^2-1)-s^2t^2=s^2t^2-1\pmod3 .
\]
Now, by \eqref{eq:theta-prod},
\[
 \psi(-q^2)^2=\frac{f_2^2f_8^2}{f_4^2}
 =\frac{f_8^2}{f_4}\cdot\frac{f_2^2}{f_4}=\psi(q^4)\varphi(-q^2),
\]
so that $\psi(-q^2)^8=\psi(q^4)^4\varphi(-q^2)^4=\psi(q^4)^4s^2t^2$.
Therefore, modulo $3$,
\begin{align*}
 \varphi(-q)^8+q^2\psi(-q^2)^8
 &\equiv t^8+(s^2t^2-1)s^2t^2
  =t^4(s^4+t^4)-s^2t^2\\
 &\equiv-t^4-s^2t^2
  =-t^2(s^2+t^2)
  \equiv\varphi(-q)^2\varphi(q^2)^2,
\end{align*}
which is \eqref{eq:L1}.  Similarly, since
$\varphi(-q^4)^2=\varphi(q^2)\varphi(-q^2)$ by \eqref{eq:phi-rel}, we have
$\varphi(-q^4)^8=\varphi(q^2)^4s^2t^2\equiv(2s^2t^2-1)s^2t^2\pmod3$ by
\eqref{eq:phi2-4}, and hence
\begin{align*}
 \varphi(-q^4)^8-q\,\varphi(-q)^4\psi(q^2)^4
 &\equiv(2s^2t^2-1)s^2t^2-t^4(s^4-t^4)
  =t^4(s^4+t^4)-s^2t^2\pmod3 .
\end{align*}
As we have just seen, the last expression is congruent to
$\varphi(-q)^2\varphi(q^2)^2$ modulo $3$.  This proves \eqref{eq:L2}.
\end{proof}

\begin{lemma}\label{lem:Xi}
We have
\[
 \Omega(-q)\varphi(-q^{12})-q\,\Omega(-q^4)\varphi(-q^3)
 \equiv\varphi(-q)f_8\pmod3 .
\]
\end{lemma}

\begin{proof}
By \eqref{eq:Omega-prod} and Lemma \ref{lem:binomial}, we have
$\Omega(-q)\equiv f_2^5/f_1^2\pmod3$.  Hence, by \eqref{eq:theta-prod} and
Lemma \ref{lem:binomial},
\begin{equation}\label{eq:Xi1}
 \Omega(-q)\varphi(-q^{12})-q\,\Omega(-q^4)\varphi(-q^3)
 \equiv\frac{f_2^5f_4^6}{f_1^2f_8^3}-q\frac{f_1^6f_8^5}{f_2^3f_4^2}
 \pmod3 .
\end{equation}
On the other hand, a direct calculation using \eqref{eq:theta-prod} shows
that
\[
 \frac{f_2^5f_4^6}{f_1^2f_8^3}
 =\frac{f_1^2f_8}{f_2}\cdot
  \frac{\varphi(-q^4)^8}{\varphi(-q)^2\varphi(q^2)^2}
 \qquad\text{and}\qquad
 \frac{f_1^6f_8^5}{f_2^3f_4^2}
 =\frac{f_1^2f_8}{f_2}\cdot
  \frac{\varphi(-q)^4\psi(q^2)^4}{\varphi(-q)^2\varphi(q^2)^2}.
\]
Thus the right-hand side of \eqref{eq:Xi1} equals
\[
 \frac{f_1^2f_8}{f_2}\cdot
 \frac{\varphi(-q^4)^8-q\,\varphi(-q)^4\psi(q^2)^4}
      {\varphi(-q)^2\varphi(q^2)^2},
\]
which is congruent to $f_1^2f_8/f_2=\varphi(-q)f_8$ modulo $3$ by
\eqref{eq:L2}.
\end{proof}

\begin{lemma}\label{lem:T}
We have
\begin{align}
 \varphi(-q^3)\varphi(q^6)-2q\,\Omega(-q)\Omega(q^2)
 &=\varphi(-q)\varphi(q^2),\label{eq:T1}\\
 \varphi(-q^3)\varphi(-q^{24})+2q^3\,\Omega(-q)\Omega(-q^8)
 &=\varphi(-q^4)\varphi(-q^8).\label{eq:T2}
\end{align}
\end{lemma}

\begin{proof}
We first prove \eqref{eq:T2}.  We compute, in two different ways, the series
obtained from
\[
 \varphi(-q)\varphi(-q^8)
 =\sum_{x,y=-\infty}^{\infty}(-1)^{x+y}q^{x^2+8y^2}
\]
by extracting the terms in which the exponent of $q$ is divisible by $3$ and
then replacing $q^3$ by $q$.  Call the resulting series $E(q)$.

On the one hand, by \eqref{eq:phim-3diss} we have
\[
 \varphi(-q)\varphi(-q^8)
 =\bigl(\varphi(-q^9)-2q\,\Omega(-q^3)\bigr)
  \bigl(\varphi(-q^{72})-2q^8\,\Omega(-q^{24})\bigr),
\]
and the terms in which the exponent of $q$ is divisible by $3$ are
\[
 \varphi(-q^9)\varphi(-q^{72})+4q^9\,\Omega(-q^3)\Omega(-q^{24}).
\]
Therefore,
\begin{equation}\label{eq:E1}
 E(q)=\varphi(-q^3)\varphi(-q^{24})+4q^3\,\Omega(-q)\Omega(-q^8).
\end{equation}

On the other hand, $x^2+8y^2\equiv x^2-y^2\pmod3$, so the exponent
$x^2+8y^2$ is divisible by $3$ if and only if $x\equiv y\pmod3$ or
$x\equiv-y\pmod3$, and both conditions hold if and only if
$x\equiv y\equiv0\pmod3$.  Let
\[
 S(q):=\sum_{\substack{x,y=-\infty\\x\equiv y\ (\mathrm{mod}\ 3)}}^{\infty}
 (-1)^{x+y}q^{(x^2+8y^2)/3}.
\]
Replacing $y$ by $-y$ shows that the pairs with $x\equiv-y\pmod3$ contribute
the same series $S(q)$, while the pairs with $x\equiv y\equiv0\pmod3$
contribute $\varphi(-q^3)\varphi(-q^{24})$.  Hence
\begin{equation}\label{eq:E2}
 E(q)=2S(q)-\varphi(-q^3)\varphi(-q^{24}).
\end{equation}
To evaluate $S(q)$, we write $x=y+3t$ with $t\in\Z$.  Then
$(-1)^{x+y}=(-1)^t$ and
\[
 \frac{x^2+8y^2}{3}=3y^2+2ty+3t^2=2(y+t)^2+(y-t)^2 .
\]
The map $(y,t)\mapsto(u,v):=(y+t,y-t)$ is a bijection from $\Z^2$ onto the set
of pairs $(u,v)\in\Z^2$ with $u\equiv v\pmod2$, and $t=(u-v)/2$.  The pairs
with $u=2c$ and $v=2d$ both even contribute
\[
 \sum_{c,d=-\infty}^{\infty}(-1)^{c+d}q^{8c^2+4d^2}
 =\varphi(-q^8)\varphi(-q^4).
\]
The pairs with $u=2c+1$ and $v=2d+1$ both odd contribute
\[
 \sum_{c=-\infty}^{\infty}(-1)^cq^{2(2c+1)^2}
 \sum_{d=-\infty}^{\infty}(-1)^dq^{(2d+1)^2}=0,
\]
because the substitution $d\mapsto-1-d$ shows that the second sum is equal to
its own negative.  Thus $S(q)=\varphi(-q^4)\varphi(-q^8)$, and comparing
\eqref{eq:E1} with \eqref{eq:E2} gives \eqref{eq:T2}.

The proof of \eqref{eq:T1} is similar, and so we only indicate the necessary
changes.  We start from
$\varphi(-q)\varphi(q^2)=\sum_{x,y}(-1)^xq^{x^2+2y^2}$.  By
\eqref{eq:phi-3diss} and \eqref{eq:phim-3diss}, the analogue of
\eqref{eq:E1} is
$\varphi(-q^3)\varphi(q^6)-4q\,\Omega(-q)\Omega(q^2)$.  Since
$x^2+2y^2\equiv x^2-y^2\pmod3$, the analogue of \eqref{eq:E2} holds with
$\varphi(-q^3)\varphi(q^6)$ in place of $\varphi(-q^3)\varphi(-q^{24})$ and
with
\[
 S(q)=\sum_{\substack{x,y=-\infty\\x\equiv y\ (\mathrm{mod}\ 3)}}^{\infty}
 (-1)^{x}q^{(x^2+2y^2)/3}.
\]
Writing $x=y+3t$, we have $(x^2+2y^2)/3=(y+t)^2+2t^2$ and
$(-1)^x=(-1)^{y+t}$, so that $S(q)=\varphi(-q)\varphi(q^2)$.  Identity
\eqref{eq:T1} follows.
\end{proof}

\section{Congruences modulo powers of 2}
\label{sec:two}

\begin{proof}[Proof of Theorem \ref{thm:parity}]
By Lemma \ref{lem:binomial}, we have $f_{2k}\equiv f_k^2\pmod2$ for all
$k\geq1$.  Thus \eqref{eq:A-gf} gives
$\sum_{n\geq0}\A_\ell(n)q^n\equiv1\pmod2$, and \eqref{eq:factor} yields
\[
 \sum_{n\geq0}\PP_{\ell,\mu}(n)q^n\equiv\frac{f_{\ell\mu}}{f_\mu}\pmod2
 \qquad\text{and}\qquad
 \sum_{n\geq0}B_{\ell,\mu}(n)q^n\equiv\frac{f_\mu}{f_{\ell\mu}}\pmod2 .
\]
Both of these are power series in $q^\mu$, which proves the first assertion.
Replacing $q^\mu$ by $q$, we obtain
\[
 \sum_{n\geq0}\PP_{\ell,\mu}(\mu n)q^n\equiv\frac{f_\ell}{f_1}
 =\sum_{n\geq0}p_\ell(n)q^n\pmod2
\]
and
\[
 \sum_{n\geq0}B_{\ell,\mu}(\mu n)q^n\equiv\frac{f_1}{f_\ell}
 \equiv\frac{f_2f_\ell}{f_1f_{2\ell}}
 =\sum_{n\geq0}d_\ell(n)q^n\pmod2 .
\]
This completes the proof.
\end{proof}

For the remaining proofs in this section, we set
\[
 T(q):=\sum_{k=1}^{\infty}(-1)^kq^{k^2},
\]
so that $\varphi(-q)=1+2T(q)$.  By \eqref{eq:A-gf} and
\eqref{eq:theta-prod}, we have
\begin{equation}\label{eq:A-T}
 \sum_{n\geq0}\A_\ell(n)q^n=\frac{\varphi(-q^\ell)}{\varphi(-q)}
 =\frac{1+2T(q^\ell)}{1+2T(q)} .
\end{equation}
Since $1/(1+2T)\equiv1-2T+4T^2-8T^3\pmod{16}$, it follows that
\begin{equation}\label{eq:A-16}
\begin{split}
 \sum_{n\geq0}\A_\ell(n)q^n\equiv{}&1+2\bigl(T(q^\ell)-T(q)\bigr)
 +4\bigl(T(q)^2-T(q)T(q^\ell)\bigr)\\
 &+8\bigl(T(q)^2T(q^\ell)-T(q)^3\bigr)\pmod{16}.
\end{split}
\end{equation}

\begin{proof}[Proof of Theorem \ref{thm:mod4} and Corollary
\ref{cor:mod4-prime}]
From \eqref{eq:A-16}, we have
\[
 \sum_{n\geq0}\A_\ell(n)q^n\equiv
 1+2\sum_{k=1}^{\infty}(-1)^k\bigl(q^{\ell k^2}-q^{k^2}\bigr)\pmod4 .
\]
Hence, if $n\geq1$ and $\A_\ell(n)\not\equiv0\pmod4$, then $n=k^2$ or
$n=\ell k^2$ for some positive integer $k$.  If $n=\mu m+r$, this implies
that $r\in\QR_\mu$ or $r\in\ell\QR_\mu$.  Therefore, under the hypothesis of
Theorem \ref{thm:mod4}, we have $\A_\ell(\mu n+r)\equiv0\pmod4$ for all
$n\geq0$.  Thanks to \eqref{eq:factor}, Lemma \ref{lem:transfer} with $m=\mu$
completes the proof of Theorem \ref{thm:mod4}.

We now prove Corollary \ref{cor:mod4-prime}.  Let $\mu=p^a$, and suppose
that $r\equiv k^2\pmod{p^a}$ or $r\equiv\ell k^2\pmod{p^a}$ for some integer
$k$.  Since $\legendre{r}{p}=-1$, the integer $r$ is not divisible by $p$, so
$p\nmid k$, and reducing modulo $p$ we find that
$\legendre{r}{p}=1$ or $\legendre{r}{p}=\legendre{\ell}{p}=1$.  This is a
contradiction.  Hence $r\notin\QR_\mu\cup\ell\QR_\mu$, and the corollary
follows from Theorem \ref{thm:mod4}.
\end{proof}

\begin{proof}[Proof of Theorem \ref{thm:mod8}]
We first prove part (a).  Since
$T(q)^2\equiv T(q^2)\pmod2$, the congruence \eqref{eq:A-16} gives
\[
 \sum_{n\geq0}\A_\ell(n)q^n\equiv1+2\bigl(T(q^\ell)-T(q)\bigr)
 +4\bigl(T(q^2)-T(q)T(q^\ell)\bigr)\pmod8 .
\]
Thus, if $n\geq1$ and $\A_\ell(n)\not\equiv0\pmod8$, then $n$ has one of the
forms
\begin{equation}\label{eq:forms8}
 x^2,\qquad \ell x^2,\qquad 2x^2,\qquad x^2+\ell y^2,
\end{equation}
where $x$ and $y$ are positive integers.  Since $p$ is odd and $p\nmid\ell$,
integers of the first three forms have even $p$-adic valuation.  The same is
true for integers of the fourth form by Lemma \ref{lem:binary} with
$(A,B)=(1,\ell)$.  This proves that $\A_\ell(n)\equiv0\pmod8$ whenever
$v_p(n)$ is odd.

Similarly, using $T(q)^2\equiv T(q^2)\pmod2$ in the last term of
\eqref{eq:A-16} only, we see that if $n\geq1$ and
$\A_\ell(n)\not\equiv0\pmod{16}$, then $n$ has one of the forms
\[
 x^2,\qquad \ell x^2,\qquad x^2+y^2,\qquad x^2+\ell y^2,\qquad
 2x^2+\ell y^2,\qquad 2x^2+y^2,
\]
where $x$ and $y$ are positive integers.  Suppose now that
$p\equiv7\pmod8$.  Then $\legendre{-1}{p}=-1$ and $\legendre{2}{p}=1$, so
that
\[
 \legendre{-1}{p}=\legendre{-2}{p}=\legendre{-\ell}{p}
 =\legendre{-2\ell}{p}=-1 .
\]
By Lemma \ref{lem:binary}, integers of each of the six forms above have even
$p$-adic valuation, and so $\A_\ell(n)\equiv0\pmod{16}$ whenever $v_p(n)$ is
odd.

To prove part (b), note that $v_p(\mu n+r)=v_p(r)$ for all $n\geq0$, because
$v_p(r)<v_p(\mu)$.  Thus part (a) shows that
$\A_\ell(\mu n+r)\equiv0\pmod8$, respectively modulo $16$, for all $n\geq0$,
and part (b) follows from \eqref{eq:factor} and Lemma \ref{lem:transfer}
with $m=\mu$.
\end{proof}

\begin{proof}[Proof of Corollary \ref{cor:examples}]
We have $\QR_3=\QR_4=\{0,1\}$ and $\QR_9=\{0,1,4,7\}$.  It is now easy to
check that $r\notin\QR_\mu\cup\ell\QR_\mu$ for each of the five triples
$(\ell,\mu,r)$ in the first display of the corollary, so the congruences modulo
$4$ follow from Theorem \ref{thm:mod4}.

For $(\ell,\mu)=(4,9)$ we apply Theorem \ref{thm:mod8}(b) with $p=3$; here
$\legendre{-4}{3}=-1$, and $v_3(r)=1<2=v_3(9)$ for $r\in\{3,6\}$.  For
$(\ell,\mu)=(2,49)$ we apply Theorem \ref{thm:mod8}(b) with $p=7$; here
$7\equiv7\pmod8$, $\legendre{-2}{7}=-1$, and $v_7(7s)=1<2=v_7(49)$ for
$1\leq s\leq6$.

Finally, let $(\ell,\mu,r)=(5,4,3)$.  No integer of any of the four forms in
\eqref{eq:forms8} with $\ell=5$ is congruent to $3$ modulo $4$, since
$x^2$, $5x^2$, $2x^2$, and $x^2+5y^2$ are congruent to $0$, $1$, or $2$
modulo $4$.  Hence $\A_5(4n+3)\equiv0\pmod8$ for all $n\geq0$, and the
claim follows from \eqref{eq:factor} and Lemma \ref{lem:transfer} with
$m=4$.
\end{proof}

\begin{proof}[Proof of \eqref{eq:B32}]
By \eqref{eq:A-16} with $\ell=3$, we have
\[
 \sum_{n\geq0}\A_3(n)q^n\equiv
 1+2\sum_{k=1}^{\infty}(-1)^k\bigl(q^{3k^2}-q^{k^2}\bigr)\pmod4 .
\]
The terms with odd exponents are those with $k$ odd.  Writing $k=2j+1$ and
noting that $k^2=8\cdot\frac{j(j+1)}{2}+1$, we find that these terms are
congruent, modulo $4$, to $2q\psi(q^8)+2q^3\psi(q^{24})$.  Hence
\[
 \sum_{n\geq0}\A_3(2n+1)q^n\equiv2\bigl(\psi(q^4)+q\psi(q^{12})\bigr)
 \pmod4 .
\]
By \eqref{eq:factor} with $(\ell,\mu)=(3,2)$ and Lemma \ref{lem:transfer}
with $m=2$, it follows that
\begin{equation}\label{eq:B32-odd}
 \sum_{n\geq0}B_{3,2}(2n+1)q^n\equiv
 2\frac{f_1}{f_3}\bigl(\psi(q^4)+q\psi(q^{12})\bigr)\pmod4 .
\end{equation}
Now $\psi(q^k)=f_{2k}^2/f_k\equiv f_k^3\pmod2$ by \eqref{eq:theta-prod} and
Lemma \ref{lem:binomial}.  Moreover, reducing Lemma \ref{lem:2diss} modulo
$2$ gives
\[
 \frac{f_3^3}{f_1}\equiv f_4^2+q\frac{f_{12}^3}{f_4}\pmod2,
 \qquad\text{that is,}\qquad
 f_4^3+qf_{12}^3\equiv\frac{f_3^3f_4}{f_1}\pmod2 .
\]
Thus \eqref{eq:B32-odd} becomes
\[
 \sum_{n\geq0}B_{3,2}(2n+1)q^n\equiv
 2\frac{f_1}{f_3}\cdot\frac{f_3^3f_4}{f_1}=2f_3^2f_4\equiv2f_4f_6\pmod4 .
\]
The series $f_4f_6$ contains only even powers of $q$.  Extracting the terms
with odd exponents therefore gives $B_{3,2}(4n+3)\equiv0\pmod4$ for all
$n\geq0$.
\end{proof}

\section{Congruences modulo 3}\label{sec:three}

Throughout this section, all congruences between power series are modulo $3$
unless stated otherwise.  We will repeatedly use the following consequences
of \eqref{eq:theta-prod}, \eqref{eq:Omega-prod}, and
Lemma \ref{lem:binomial}:
\begin{equation}\label{eq:cubes}
 \varphi(-q)^3\equiv\varphi(-q^3)
 \qquad\text{and}\qquad
 \Omega(-q)\equiv\frac{f_2^5}{f_1^2}\pmod3 .
\end{equation}

\begin{proof}[Proof of \eqref{eq:P23} and \eqref{eq:B23}]
By \eqref{eq:A-gf} and Lemma \ref{lem:binomial},
\[
 \sum_{n\geq0}\A_2(n)q^n=\frac{f_2^3}{f_1^2f_4}
 =\frac{f_2^3}{f_1^3}\cdot\frac{f_1}{f_4}
 \equiv\frac{f_6}{f_3}\cdot\frac{f_1}{f_4}\pmod3 .
\]
We now employ the $3$-dissection \eqref{eq:f1f4-3diss}.  Extracting the terms
of the form $q^{3n+1}$, dividing by $q$, and replacing $q^3$ by $q$, we
obtain
\begin{equation}\label{eq:A2-1}
 \sum_{n\geq0}\A_2(3n+1)q^n\equiv
 -\frac{f_2}{f_1}\cdot\frac{f_1f_6^4}{f_3^2f_4^3}
 =-\frac{f_2f_6^4}{f_3^2f_4^3}\pmod3 .
\end{equation}
In the same way, extracting the terms of the form $q^{3n+2}$ gives
\begin{equation}\label{eq:A2-2}
 \sum_{n\geq0}\A_2(3n+2)q^n\equiv
 -\frac{f_2}{f_1}\cdot\frac{f_2^2f_3f_{12}^3}{f_4^4f_6^2}
 =-\frac{f_2^3f_3f_{12}^3}{f_1f_4^4f_6^2}\pmod3 .
\end{equation}

By \eqref{eq:factor} with $(\ell,\mu)=(2,3)$ and Lemma \ref{lem:transfer}
with $m=3$, together with \eqref{eq:A2-1}, we have
\begin{align*}
 \sum_{n\geq0}\PP_{2,3}(3n+1)q^n
 &=\frac{f_1f_4}{f_2^2}\sum_{n\geq0}\A_2(3n+1)q^n
 \equiv-\frac{f_1f_6^4}{f_2f_3^2f_4^2}\\
 &\equiv-\frac{f_6^4}{f_3^2f_{12}}\cdot\frac{f_1f_4}{f_2}
 =-\frac{f_6^4}{f_3^2f_{12}}\,\psi(-q)\pmod3,
\end{align*}
where we used $f_4^3\equiv f_{12}\pmod3$.  By \eqref{eq:psim-3diss}, the
series $\psi(-q)$ contains no terms of the form $q^{3n+2}$.  Since
$f_6^4/(f_3^2f_{12})$ is a function of $q^3$, we conclude that
$\PP_{2,3}(3(3n+2)+1)\equiv0\pmod3$ for all $n\geq0$, which is
\eqref{eq:P23}.

Similarly, \eqref{eq:factor}, Lemma \ref{lem:transfer}, and \eqref{eq:A2-2}
give
\begin{align*}
 \sum_{n\geq0}B_{2,3}(3n+2)q^n
 &=\frac{f_1}{f_2}\sum_{n\geq0}\A_2(3n+2)q^n
 \equiv-\frac{f_2^2f_3f_{12}^3}{f_4^4f_6^2}\\
 &\equiv-\frac{f_3f_{12}^2}{f_6^2}\cdot\frac{f_2^2}{f_4}
 =-\frac{f_3f_{12}^2}{f_6^2}\,\varphi(-q^2)\pmod3 .
\end{align*}
By \eqref{eq:phim-3diss} with $q$ replaced by $q^2$, the series
$\varphi(-q^2)$ contains no terms of the form $q^{3n+1}$.  Hence
$B_{2,3}(3(3n+1)+2)\equiv0\pmod3$ for all $n\geq0$, which is \eqref{eq:B23}.
\end{proof}

\begin{proof}[Proof of Theorem \ref{thm:3family}]
Let $j\geq1$ be odd, and write $j=2\alpha+1$.  Then
$3^j(3n+2)=9^\alpha(9n+6)$, so the first congruence in \eqref{eq:HS} states
that $\A_2(3^{j+1}n+2\cdot3^j)\equiv0\pmod{12}$ for all $n\geq0$.  Since
$3^{j+1}$ divides $\mu$, the factors multiplying
$\sum_{n\geq0}\A_2(n)q^n$ in \eqref{eq:factor} are power series in
$q^{3^{j+1}}$, and Lemma \ref{lem:transfer} with $m=3^{j+1}$ and
$r=2\cdot3^j$ gives the result.  If $j\geq2$ is even, write $j=2\alpha+2$.
Then $3^j(3n+1)=9^\alpha(27n+9)$, and the same argument applies with the
second congruence in \eqref{eq:HS} and with $r=3^j$.
\end{proof}

\begin{remark}
The dissections above lead to a short proof of the congruences \eqref{eq:HS}
modulo $3$.  Indeed, extracting the terms of the form $q^{3n}$ from
\eqref{eq:f1f4-3diss} as in the proof of \eqref{eq:P23} gives
\[
 \sum_{n\geq0}\A_2(3n)q^n\equiv\frac{f_2^2f_3f_6}{f_1f_4^3}
 \equiv\frac{f_1^2}{f_2}\cdot\frac{f_6^2}{f_{12}}
 =\varphi(-q)\varphi(-q^6)\pmod3 .
\]
By \eqref{eq:phim-3diss}, extracting the terms of the form $q^{3n}$ from
$\varphi(-q)\varphi(-q^6)$ and replacing $q^3$ by $q$ gives
$\varphi(-q^3)\varphi(-q^2)$, and repeating this operation gives
$\varphi(-q)\varphi(-q^6)$ again.  It follows by induction that
$\sum_{n\geq0}\A_2(3^jn)q^n$ is congruent modulo $3$ to
$\varphi(-q)\varphi(-q^6)$ if $j$ is odd and to
$\varphi(-q^2)\varphi(-q^3)$ if $j$ is even.  The first of these products
has no terms of the form $q^{3n+2}$ and the second has no terms of the form
$q^{3n+1}$.
\end{remark}

We now turn to the case $\ell=4$.  The key is the following lemma.

\begin{lemma}\label{lem:A4}
We have
\begin{align}
 \sum_{n\geq0}\A_4(3n)q^n
 &\equiv\frac{\varphi(-q^4)^3\varphi(q^2)^2}{\varphi(-q)}\pmod3,
 \label{eq:A4-3n}\\
 \sum_{n\geq0}\A_4(9n)q^n
 &\equiv\varphi(-q)\varphi(-q^4)\varphi(q^2)^2\pmod3.\label{eq:A4-9n}
\end{align}
\end{lemma}

\begin{proof}
By \eqref{eq:A-T} and \eqref{eq:cubes},
\begin{equation}\label{eq:A4-start}
 \sum_{n\geq0}\A_4(n)q^n=\frac{\varphi(-q^4)}{\varphi(-q)}
 \equiv\frac{\varphi(-q)^2\varphi(-q^4)}{\varphi(-q^3)}\pmod3 .
\end{equation}
Write $a:=\varphi(-q^9)$, $b:=\Omega(-q^3)$, $c:=\varphi(-q^{36})$, and
$d:=\Omega(-q^{12})$, so that $\varphi(-q)=a-2qb$ and
$\varphi(-q^4)=c-2q^4d$ by \eqref{eq:phim-3diss}.  Then
\[
 \varphi(-q)^2\varphi(-q^4)
 =a^2c-4qabc+4q^2b^2c-2q^4a^2d+8q^5abd-8q^6b^2d .
\]
The terms in which the exponent of $q$ is divisible by $3$ are
$a^2c-8q^6b^2d$.  Extracting these terms from \eqref{eq:A4-start} and
replacing $q^3$ by $q$, we obtain
\begin{equation}\label{eq:A4-two}
 \sum_{n\geq0}\A_4(3n)q^n\equiv
 \frac{\varphi(-q^3)^2\varphi(-q^{12})+q^2\,\Omega(-q)^2\Omega(-q^4)}
      {\varphi(-q)}\pmod3 .
\end{equation}
By \eqref{eq:cubes} we have
$\varphi(-q^3)^2\varphi(-q^{12})\equiv\varphi(-q)^6\varphi(-q^4)^3$.
Moreover, by \eqref{eq:cubes} and \eqref{eq:theta-prod},
\[
 \Omega(-q)^2\Omega(-q^4)\equiv\frac{f_2^{10}f_8^5}{f_1^4f_4^2}
 =\frac{f_4^6}{f_8^3}\cdot\frac{f_2^2}{f_1^4}\cdot
  \frac{f_2^8f_8^8}{f_4^8}
 =\frac{\varphi(-q^4)^3}{\varphi(-q)^2}\,\psi(-q^2)^8 .
\]
Hence \eqref{eq:A4-two} and \eqref{eq:L1} give
\[
 \sum_{n\geq0}\A_4(3n)q^n\equiv
 \frac{\varphi(-q^4)^3}{\varphi(-q)^3}
 \bigl(\varphi(-q)^8+q^2\psi(-q^2)^8\bigr)
 \equiv\frac{\varphi(-q^4)^3\varphi(q^2)^2}{\varphi(-q)}\pmod3,
\]
which is \eqref{eq:A4-3n}.

To prove \eqref{eq:A4-9n}, we use \eqref{eq:cubes} to rewrite
\eqref{eq:A4-3n} in the form
\begin{equation}\label{eq:A4-rewrite}
 \sum_{n\geq0}\A_4(3n)q^n\equiv
 \frac{\varphi(-q^{12})}{\varphi(-q^3)}
 \bigl(\varphi(-q)\varphi(q^2)\bigr)^2\pmod3 .
\end{equation}
Now write $A:=\varphi(q^{18})$ and $B:=\Omega(q^6)$, and let $a$ and $b$ be
as above, so that $\varphi(q^2)=A+2q^2B$ by \eqref{eq:phi-3diss}.  Then
\[
 \varphi(-q)\varphi(q^2)=(aA-4q^3bB)-2qbA+2q^2aB,
\]
and the terms of $\bigl(\varphi(-q)\varphi(q^2)\bigr)^2$ in which the
exponent of $q$ is divisible by $3$ are
\[
 (aA-4q^3bB)^2+2(-2qbA)(2q^2aB)=(aA-4q^3bB)^2-8q^3abAB .
\]
Put $\Phi:=\varphi(-q)\varphi(q^2)$ and $W:=\Omega(-q)\Omega(q^2)$.  After
$q^3$ is replaced by $q$, the products $aA$ and $bB$ become
$\varphi(-q^3)\varphi(q^6)$ and $W$, respectively, and \eqref{eq:T1} states
that $\varphi(-q^3)\varphi(q^6)=\Phi+2qW$.  Thus the displayed expression
becomes
\[
 (\Phi-2qW)^2-8qW(\Phi+2qW)=\Phi^2-12q\Phi W-12q^2W^2\equiv\Phi^2\pmod3 .
\]
Extracting the terms of the form $q^{3n}$ from \eqref{eq:A4-rewrite} and
replacing $q^3$ by $q$ therefore gives
\[
 \sum_{n\geq0}\A_4(9n)q^n\equiv
 \frac{\varphi(-q^4)}{\varphi(-q)}\,\varphi(-q)^2\varphi(q^2)^2
 =\varphi(-q)\varphi(-q^4)\varphi(q^2)^2\pmod3,
\]
which is \eqref{eq:A4-9n}.
\end{proof}

\begin{proof}[Proof of \eqref{eq:P43}, \eqref{eq:P49}, and \eqref{eq:B49}]
By \eqref{eq:factor} with $(\ell,\mu)=(4,3)$, Lemma \ref{lem:transfer} with
$m=3$, and \eqref{eq:A4-3n}, we have
\[
 \sum_{n\geq0}\PP_{4,3}(3n)q^n
 =\frac{f_1f_8}{f_2f_4}\sum_{n\geq0}\A_4(3n)q^n
 \equiv\frac{f_1f_8}{f_2f_4}\cdot\frac{f_4^6}{f_8^3}\cdot
 \frac{f_4^{10}}{f_2^4f_8^4}\cdot\frac{f_2}{f_1^2}
 =\frac{f_4^{15}}{f_1f_2^4f_8^6}\pmod3 .
\]
Since $f_4^{15}\equiv f_{12}^5$, $f_8^6\equiv f_{24}^2$, and
$1/f_2^4=f_2^2/f_2^6\equiv f_2^2/f_6^2$ modulo $3$, this yields
\[
 \sum_{n\geq0}\PP_{4,3}(3n)q^n\equiv
 \frac{f_{12}^5}{f_6^2f_{24}^2}\cdot\frac{f_2^2}{f_1}
 =\varphi(q^6)\psi(q)\pmod3 .
\]
By \eqref{eq:psi-3diss}, the series $\psi(q)$ contains no terms of the form
$q^{3n+2}$.  Therefore $\PP_{4,3}(3(3n+2))\equiv0\pmod3$ for all $n\geq0$,
which is \eqref{eq:P43}.

Next, by \eqref{eq:factor} with $(\ell,\mu)=(4,9)$, Lemma
\ref{lem:transfer} with $m=9$, and \eqref{eq:A4-9n},
\begin{align*}
 \sum_{n\geq0}\PP_{4,9}(9n)q^n
 &=\frac{f_1f_8}{f_2f_4}\sum_{n\geq0}\A_4(9n)q^n
 \equiv\frac{f_1f_8}{f_2f_4}\cdot\frac{f_1^2}{f_2}\cdot\frac{f_4^2}{f_8}
 \cdot\frac{f_4^{10}}{f_2^4f_8^4}
 =\frac{f_1^3f_4^{11}}{f_2^6f_8^4}\\
 &\equiv\frac{f_3f_{12}^3}{f_6^2f_{24}}\cdot\frac{f_4^2}{f_8}
 =\frac{f_3f_{12}^3}{f_6^2f_{24}}\,\varphi(-q^4)\pmod3 .
\end{align*}
By \eqref{eq:phim-3diss} with $q$ replaced by $q^4$, the series
$\varphi(-q^4)$ contains no terms of the form $q^{3n+2}$.  Hence
$\PP_{4,9}(9(3n+2))\equiv0\pmod3$ for all $n\geq0$, which is \eqref{eq:P49}.
In the same way,
\begin{align*}
 \sum_{n\geq0}B_{4,9}(9n)q^n
 &=\frac{f_1}{f_4}\sum_{n\geq0}\A_4(9n)q^n
 \equiv\frac{f_1}{f_4}\cdot\frac{f_1^2}{f_2}\cdot\frac{f_4^2}{f_8}
 \cdot\frac{f_4^{10}}{f_2^4f_8^4}
 =\frac{f_1^3f_4^{6}}{f_2^3f_8^3}\cdot\frac{f_4^5}{f_2^2f_8^2}\\
 &\equiv\frac{f_3f_{12}^2}{f_6f_{24}}\,\varphi(q^2)\pmod3 .
\end{align*}
By \eqref{eq:phi-3diss} with $q$ replaced by $q^2$, the series
$\varphi(q^2)$ contains no terms of the form $q^{3n+1}$.  Hence
$B_{4,9}(9(3n+1))\equiv0\pmod3$ for all $n\geq0$, which is \eqref{eq:B49}.
\end{proof}

Finally, we treat the case $\ell=8$.

\begin{lemma}\label{lem:A8}
We have
\begin{align}
 \sum_{n\geq0}\A_8(3n)q^n
 &\equiv\frac{\varphi(-q^3)\varphi(-q^4)\varphi(-q^8)}{\varphi(-q)}\pmod3,
 \label{eq:A8-3n}\\
 \sum_{n\geq0}\A_8(3n+1)q^n
 &\equiv2\,\frac{\Omega(-q)\varphi(-q^4)\varphi(-q^8)}{\varphi(-q)}\pmod3,
 \label{eq:A8-3n1}\\
 \sum_{n\geq0}\A_8(9n+3)q^n
 &\equiv2\,\varphi(-q)\varphi(-q^4)\varphi(-q^8)f_8\pmod3.
 \label{eq:A8-9n3}
\end{align}
\end{lemma}

\begin{proof}
As in \eqref{eq:A4-start}, we have
\begin{equation}\label{eq:A8-start}
 \sum_{n\geq0}\A_8(n)q^n=\frac{\varphi(-q^8)}{\varphi(-q)}
 \equiv\frac{\varphi(-q)^2\varphi(-q^8)}{\varphi(-q^3)}\pmod3 .
\end{equation}
Let $a:=\varphi(-q^9)$ and $b:=\Omega(-q^3)$ as before, and write
$c':=\varphi(-q^{72})$ and $d':=\Omega(-q^{24})$, so that
$\varphi(-q^8)=c'-2q^8d'$ by \eqref{eq:phim-3diss}.  Then
\[
 \varphi(-q)^2\varphi(-q^8)
 =a^2c'-4qabc'+4q^2b^2c'-2q^8a^2d'+8q^9abd'-8q^{10}b^2d' .
\]
The terms in which the exponent of $q$ is congruent to $0$ modulo $3$ are
$a(ac'+8q^9bd')$, and those in which the exponent is congruent to $1$ modulo
$3$ are $-4qb(ac'+2q^9bd')$.  Extracting these terms from
\eqref{eq:A8-start}, we obtain
\begin{align*}
 \sum_{n\geq0}\A_8(3n)q^n&\equiv
 \frac{\varphi(-q^3)}{\varphi(-q)}
 \bigl(\varphi(-q^3)\varphi(-q^{24})+8q^3\,\Omega(-q)\Omega(-q^8)\bigr),\\
 \sum_{n\geq0}\A_8(3n+1)q^n&\equiv
 -4\,\frac{\Omega(-q)}{\varphi(-q)}
 \bigl(\varphi(-q^3)\varphi(-q^{24})+2q^3\,\Omega(-q)\Omega(-q^8)\bigr).
\end{align*}
Since $8\equiv2$ and $-4\equiv2$ modulo $3$, the identity \eqref{eq:T2} turns
these congruences into \eqref{eq:A8-3n} and \eqref{eq:A8-3n1}.

To prove \eqref{eq:A8-9n3}, we note that
$\varphi(-q^8)/\varphi(-q)=\sum_{n\geq0}\A_8(n)q^n$, so that
\eqref{eq:A8-3n} can be written as
\begin{equation}\label{eq:A8-re}
 \sum_{n\geq0}\A_8(3n)q^n\equiv\varphi(-q^3)\cdot\varphi(-q^4)
 \sum_{n\geq0}\A_8(n)q^n\pmod3 .
\end{equation}
By \eqref{eq:phim-3diss} we have
$\varphi(-q^4)=\varphi(-q^{36})-2q^4\,\Omega(-q^{12})$.  Hence the terms of
the form $q^{3n+1}$ in $\varphi(-q^4)\sum_{n\geq0}\A_8(n)q^n$ are
\[
 \varphi(-q^{36})\sum_{n\geq0}\A_8(3n+1)q^{3n+1}
 -2q^4\,\Omega(-q^{12})\sum_{n\geq0}\A_8(3n)q^{3n} .
\]
Extracting the terms of the form $q^{3n+1}$ from \eqref{eq:A8-re}, dividing
by $q$, replacing $q^3$ by $q$, and then using \eqref{eq:A8-3n} and
\eqref{eq:A8-3n1}, we find that
\begin{align*}
 \sum_{n\geq0}\A_8(9n+3)q^n
 &\equiv\varphi(-q)\Bigl(\varphi(-q^{12})\sum_{n\geq0}\A_8(3n+1)q^n
  -2q\,\Omega(-q^4)\sum_{n\geq0}\A_8(3n)q^n\Bigr)\\
 &\equiv2\,\varphi(-q^4)\varphi(-q^8)
  \bigl(\Omega(-q)\varphi(-q^{12})-q\,\Omega(-q^4)\varphi(-q^3)\bigr)
  \pmod3 .
\end{align*}
Lemma \ref{lem:Xi} now gives \eqref{eq:A8-9n3}.
\end{proof}

\begin{proof}[Proof of \eqref{eq:P83} and \eqref{eq:P89}]
By \eqref{eq:factor} with $(\ell,\mu)=(8,3)$, Lemma \ref{lem:transfer} with
$m=3$, \eqref{eq:A8-3n1}, \eqref{eq:theta-prod}, and \eqref{eq:Omega-prod},
\begin{align*}
 \sum_{n\geq0}\PP_{8,3}(3n+1)q^n
 &=\frac{f_1f_{16}}{f_2f_8}\sum_{n\geq0}\A_8(3n+1)q^n\\
 &\equiv2\,\frac{f_1f_{16}}{f_2f_8}\cdot\frac{f_1f_6^2}{f_2f_3}\cdot
 \frac{f_4^2}{f_8}\cdot\frac{f_8^2}{f_{16}}\cdot\frac{f_2}{f_1^2}
 =2\,\frac{f_6^2}{f_3}\cdot\frac{f_4^2}{f_2}
 =2\,\frac{f_6^2}{f_3}\,\psi(q^2)\pmod3 .
\end{align*}
By \eqref{eq:psi-3diss} with $q$ replaced by $q^2$, the series $\psi(q^2)$
contains no terms of the form $q^{3n+1}$.  Therefore
$\PP_{8,3}(3(3n+1)+1)\equiv0\pmod3$ for all $n\geq0$, which is
\eqref{eq:P83}.

Similarly, by \eqref{eq:factor} with $(\ell,\mu)=(8,9)$, Lemma
\ref{lem:transfer} with $m=9$, and \eqref{eq:A8-9n3},
\begin{align*}
 \sum_{n\geq0}\PP_{8,9}(9n+3)q^n
 &=\frac{f_1f_{16}}{f_2f_8}\sum_{n\geq0}\A_8(9n+3)q^n\\
 &\equiv2\,\frac{f_1f_{16}}{f_2f_8}\cdot\frac{f_1^2}{f_2}\cdot
 \frac{f_4^2}{f_8}\cdot\frac{f_8^2}{f_{16}}\cdot f_8
 =2\,\frac{f_1^3f_4^3}{f_2^3}\cdot\frac{f_2f_8}{f_4}
 \equiv2\,\frac{f_3f_{12}}{f_6}\,\psi(-q^2)\pmod3 .
\end{align*}
By \eqref{eq:psim-3diss} with $q$ replaced by $q^2$, the series
$\psi(-q^2)$ contains no terms of the form $q^{3n+1}$.  Therefore
$\PP_{8,9}(9(3n+1)+3)\equiv0\pmod3$ for all $n\geq0$, which is
\eqref{eq:P89}.  This completes the proof of Theorem \ref{thm:mod3}.
\end{proof}

\section{Congruences modulo 5}\label{sec:five}

Throughout this section, all congruences between power series are modulo
$5$.  We begin with two observations which follow from Lemma
\ref{lem:RR}.  First, writing $\rho:=1/R(q^5)$ and
cubing \eqref{eq:f1-5diss}, we find that
\begin{equation}\label{eq:f1cube}
 f_1^3=f_{25}^3\Bigl(\rho^3-3q\rho^2+5q^3-\frac{3q^5}{\rho^2}
 -\frac{q^6}{\rho^3}\Bigr).
\end{equation}
Since $\rho$ is a function of $q^5$, we see that
\begin{equation}\label{eq:f1cube-classes}
 \text{modulo $5$, the series $f_1^3$ contains only terms of the forms
 $q^{5n}$ and $q^{5n+1}$.}
\end{equation}
Second, by \eqref{eq:f1-5diss}, the series $f_1$ contains only terms of the
forms $q^{5n}$, $q^{5n+1}$, and $q^{5n+2}$.  Multiplying, we conclude that
\begin{equation}\label{eq:f1four-classes}
 \text{modulo $5$, the series $f_1^4=f_1\cdot f_1^3$ contains no terms of
 the form $q^{5n+4}$.}
\end{equation}

\begin{proof}[Proof of \eqref{eq:B52}]
By \eqref{eq:B-gf} and Lemma \ref{lem:binomial},
\begin{equation}\label{eq:B52-start}
 \sum_{n\geq0}B_{5,2}(n)q^n=\frac{f_2^2f_5^2}{f_1^2f_{10}^2}
 \equiv\frac{f_5}{f_{10}^2}\,f_1^3f_2^2\pmod5 .
\end{equation}
Let $\rho:=1/R(q^5)$ and $\tau:=1/R(q^{10})$.  Squaring
\eqref{eq:f1-5diss} with $q$ replaced by $q^2$ gives
\[
 f_2^2=f_{50}^2\Bigl(\tau^2-2q^2\tau-q^4+\frac{2q^6}{\tau}
 +\frac{q^8}{\tau^2}\Bigr).
\]
We multiply this by \eqref{eq:f1cube} and extract the terms of the form
$q^{5n+2}$.  Modulo $5$, these terms are
\[
 f_{25}^3f_{50}^2\Bigl(\bigl(\rho^3-\frac{3q^5}{\rho^2}\bigr)(-2q^2\tau)
 +\bigl(-3q\rho^2-\frac{q^6}{\rho^3}\bigr)\frac{2q^6}{\tau}\Bigr)
 =-2q^2f_{25}^3f_{50}^2\Bigl(\rho^3\tau+\frac{q^{10}}{\rho^3\tau}
 +3q^5\bigl(\frac{\rho^2}{\tau}-\frac{\tau}{\rho^2}\bigr)\Bigr).
\]
Dividing by $q^2$, replacing $q^5$ by $q$, and using
\eqref{eq:B52-start}, we obtain, with $x$, $y$, and $K$ as in Lemma
\ref{lem:RR},
\[
 \sum_{n\geq0}B_{5,2}(5n+2)q^n\equiv
 -2\,\frac{f_1f_5^3f_{10}^2}{f_2^2}
 \Bigl(x^3y+\frac{q^2}{x^3y}+3q\bigl(\frac{x^2}{y}-\frac{y}{x^2}\bigr)\Bigr)
 \pmod5 .
\]
By \eqref{eq:BB1}, the expression in parentheses equals
\[
 K+2q+\frac{4q^2}{K}+\frac{12q^2}{K}=K+2q+\frac{16q^2}{K}
 \equiv\frac{(K+q)^2}{K}\equiv\frac{(K-4q)(K+q)}{K}\pmod5 .
\]
Thus, by \eqref{eq:BB2},
\begin{equation}\label{eq:B52-diss}
 \sum_{n\geq0}B_{5,2}(5n+2)q^n\equiv
 3\,\frac{f_1f_5^3f_{10}^2}{f_2^2}\cdot
 \frac{f_1^3f_5}{f_2f_{10}^3}\cdot\frac{f_2^4f_5^2}{f_1^2f_{10}^4}\cdot
 \frac{f_1f_{10}^5}{f_2f_5^5}
 =3f_5f_1^3\pmod5 .
\end{equation}
By \eqref{eq:f1cube-classes}, the right-hand side of \eqref{eq:B52-diss}
contains no terms of the forms $q^{5n+2}$, $q^{5n+3}$, or $q^{5n+4}$ modulo
$5$.  Hence $B_{5,2}(5(5n+s)+2)\equiv0\pmod5$ for $s\in\{2,3,4\}$ and all
$n\geq0$, which is \eqref{eq:B52}.
\end{proof}

For the function $\PP_{5,2}(n)$ we need the following lemma.

\begin{lemma}\label{lem:c}
Define integers $c(n)$ by $\sum_{n\geq0}c(n)q^n:=f_1^3\varphi(-q^2)$.  Then
\[
 \sum_{n\geq0}c(5n+3)q^n\equiv\psi(q)f_4^3\pmod5 .
\]
\end{lemma}

\begin{proof}
For an odd integer $x$, put $\chi(x):=(-1)^{(x-1)/2}$.  Replacing $n$ by
$-1-n$ in \eqref{eq:jacobi} shows that
\[
 f_1^3=\frac12\sum_{n=-\infty}^{\infty}(-1)^n(2n+1)q^{n(n+1)/2}
 =\frac12\sum_{x\ \mathrm{odd}}\chi(x)\,x\,q^{(x^2-1)/8},
\]
where the last sum is over all odd integers $x$.  Therefore
\begin{equation}\label{eq:c-sum}
 \sum_{n\geq0}c(n)q^n=\frac12\sum_{\substack{x\ \mathrm{odd}\\y\in\Z}}
 \chi(x)(-1)^y\,x\,q^{(x^2+16y^2-1)/8} .
\end{equation}
The exponent $N=(x^2+16y^2-1)/8$ satisfies $N\equiv3\pmod5$ if and only if
$x^2+16y^2\equiv0\pmod5$, that is, if and only if $x\equiv2y\pmod5$ or
$x\equiv-2y\pmod5$.  Both conditions hold only if $5\mid x$, in which case
the corresponding term of \eqref{eq:c-sum} vanishes modulo $5$.  Moreover,
replacing $y$ by $-y$ interchanges the two conditions without changing the
summand.  Hence
\begin{equation}\label{eq:c-sum2}
 \sum_{n\geq0}c(5n+3)q^{5n+3}\equiv
 \sum_{\substack{x\ \mathrm{odd},\ y\in\Z\\x\equiv2y\ (\mathrm{mod}\ 5)}}
 \chi(x)(-1)^y\,x\,q^{(x^2+16y^2-1)/8}\pmod5 .
\end{equation}

We now make the change of variables
\[
 x=u-4v,\qquad y=\frac{u+v}{2},
\]
where $u$ and $v$ are odd integers.  This is a bijection between the pairs
$(u,v)$ of odd integers and the pairs $(x,y)$ appearing in
\eqref{eq:c-sum2}, the inverse being given by $v=(2y-x)/5$ and
$u=(x+8y)/5$.  A direct calculation gives
\[
 x^2+16y^2=5u^2+20v^2,
 \qquad\text{so that}\qquad
 \frac{x^2+16y^2-1}{8}=5\Bigl(\frac{u^2-1}{8}+\frac{v^2-1}{2}\Bigr)+3 .
\]
Since $x\equiv u\pmod4$, we have $\chi(x)=\chi(u)$, and thus
\[
 \chi(x)(-1)^y=(-1)^{(u-1)/2+(u+v)/2}=(-1)^{u+(v-1)/2}=-\chi(v) .
\]
Substituting in \eqref{eq:c-sum2}, dividing by $q^3$, and replacing $q^5$ by
$q$, we obtain
\[
 \sum_{n\geq0}c(5n+3)q^n\equiv
 -\sum_{u,v\ \mathrm{odd}}\chi(v)\,(u-4v)\,q^{(u^2-1)/8+(v^2-1)/2}\pmod5 .
\]
The terms involving the factor $u$ cancel in pairs under $u\mapsto-u$.
Therefore
\[
 \sum_{n\geq0}c(5n+3)q^n\equiv
 4\sum_{u\ \mathrm{odd}}q^{(u^2-1)/8}
 \sum_{v\ \mathrm{odd}}\chi(v)\,v\,q^{(v^2-1)/2}
 =4\cdot2\psi(q)\cdot2f_4^3\pmod5,
\]
where the last equality follows from the definition of $\psi(q)$ and from
\eqref{eq:jacobi} with $q$ replaced by $q^4$.  Since $16\equiv1\pmod5$, the
lemma is proved.
\end{proof}

\begin{proof}[Proof of \eqref{eq:P52}]
By \eqref{eq:P-gf}, \eqref{eq:theta-prod}, and Lemma \ref{lem:binomial},
\[
 \sum_{n\geq0}\PP_{5,2}(n)q^n=\frac{f_2^2f_5^2f_{20}}{f_1^2f_4f_{10}^2}
 \equiv\frac{f_5f_{20}}{f_{10}^2}\,f_1^3\cdot\frac{f_2^2}{f_4}
 =\frac{f_5f_{20}}{f_{10}^2}\,f_1^3\varphi(-q^2)\pmod5 .
\]
Extracting the terms of the form $q^{5n+3}$ and applying Lemma \ref{lem:c},
we obtain
\begin{equation}\label{eq:P52-diss}
 \sum_{n\geq0}\PP_{5,2}(5n+3)q^n\equiv
 \frac{f_1f_4}{f_2^2}\,\psi(q)f_4^3=f_4^4\pmod5 .
\end{equation}
By \eqref{eq:f1four-classes} with $q$ replaced by $q^4$, the series $f_4^4$
contains, modulo $5$, no terms $q^{4m}$ with $m\equiv4\pmod5$.  Since
$4m\equiv1\pmod5$ if and only if $m\equiv4\pmod5$, the right-hand side of
\eqref{eq:P52-diss} contains no terms of the form $q^{5n+1}$ modulo $5$.
Hence $\PP_{5,2}(5(5n+1)+3)\equiv0\pmod5$ for all $n\geq0$, which is
\eqref{eq:P52}.  This completes the proof of Theorem \ref{thm:mod5}.
\end{proof}

\begin{proof}[Proof of Theorem \ref{thm:5families}]
We begin with part (a).  By \eqref{eq:euler} and \eqref{eq:jacobi},
\[
 f_5f_1^3=\sum_{k=-\infty}^{\infty}\sum_{i=0}^{\infty}
 (-1)^{k+i}(2i+1)\,q^{5k(3k-1)/2+i(i+1)/2},
\]
and an exponent $N=5k(3k-1)/2+i(i+1)/2$ satisfies
\[
 24N+8=5(6k-1)^2+3(2i+1)^2 .
\]
Since $p\geq7$ and $\legendre{-15}{p}=-1$, Lemma \ref{lem:binary} with
$(A,B)=(5,3)$ shows that $v_p(24N+8)$ is even.  In other words, the
coefficient of $q^N$ in $f_5f_1^3$ is zero whenever $v_p(24N+8)$ is odd, and
by \eqref{eq:B52-diss} we then have $B_{5,2}(5N+2)\equiv0\pmod5$.  Now let
\[
 N:=p^{2\alpha+1}(pn+j)+\frac{p^{2\alpha+2}-1}{3},
\]
which is an integer because $p^2\equiv1\pmod3$.  Then
\[
 24N+8=8p^{2\alpha+1}(3pn+3j+p),
\]
and $p\nmid3j$ because $1\leq j\leq p-1$.  Hence $v_p(24N+8)=2\alpha+1$ is
odd.  Since
\[
 5N+2=5p^{2\alpha+1}(pn+j)+\frac{5p^{2\alpha+2}+1}{3},
\]
part (a) follows.

The proof of part (b) is similar.  By \eqref{eq:P52-diss}, we have
$\PP_{5,2}(5n+3)\equiv0\pmod5$ unless $n=4M$ for some integer $M\geq0$, and
$\PP_{5,2}(20M+3)$ is congruent modulo $5$ to the coefficient of $q^M$ in
$f_1^4=f_1\cdot f_1^3$.  By \eqref{eq:euler} and \eqref{eq:jacobi}, an
exponent $M$ which occurs in $f_1\cdot f_1^3$ has the form
$M=k(3k-1)/2+i(i+1)/2$, so that
\[
 24M+4=(6k-1)^2+3(2i+1)^2 .
\]
Since $p\geq5$ and $p\equiv2\pmod3$, we have $\legendre{-3}{p}=-1$, and
Lemma \ref{lem:binary} with $(A,B)=(1,3)$ shows that the coefficient of
$q^M$ in $f_1^4$ is zero whenever $v_p(24M+4)$ is odd.  Now let
\[
 M:=p^{2\alpha+1}(pn+j)+\frac{p^{2\alpha+2}-1}{6},
\]
which is an integer because $p^2\equiv1\pmod6$.  Then
$24M+4=4p^{2\alpha+1}(6pn+6j+p)$, so that $v_p(24M+4)=2\alpha+1$ is odd, and
\[
 20M+3=20p^{2\alpha+1}(pn+j)+\frac{10p^{2\alpha+2}-1}{3} .
\]
This proves part (b).
\end{proof}

\section{Congruences modulo 7 and 13}\label{sec:seven}

\begin{proof}[Proof of Theorem \ref{thm:mod7}]
By \eqref{eq:factor} with $(\ell,\mu)=(7,4)$, \eqref{eq:A-T}, and Lemma
\ref{lem:binomial},
\begin{equation}\label{eq:P74-start}
 \sum_{n\geq0}\PP_{7,4}(n)q^n
 =\frac{f_4f_{56}}{f_8f_{28}}\cdot\frac{\varphi(-q^7)}{\varphi(-q)}
 \equiv\frac{f_8^6}{f_4^6}\,\varphi(-q)^6\pmod7 .
\end{equation}
By \eqref{eq:phi-4diss} and the binomial theorem,
\[
 \varphi(-q)^6=\sum_{i=0}^{6}\binom{6}{i}\varphi(q^4)^{6-i}
 \bigl(-2q\psi(q^8)\bigr)^i,
\]
and the terms of the form $q^{4n+3}$ arise only from $i=3$.  Extracting
these terms from \eqref{eq:P74-start}, dividing by $q^3$, and replacing
$q^4$ by $q$, we obtain
\[
 \sum_{n\geq0}\PP_{7,4}(4n+3)q^n\equiv
 -160\,\frac{f_2^6}{f_1^6}\,\varphi(q)^3\psi(q^2)^3
 =-160\,\frac{f_2^6}{f_1^6}\,\psi(q)^6
 =-160\,\frac{f_2^{18}}{f_1^{12}}\pmod7,
\]
where we used \eqref{eq:psi-rel} and \eqref{eq:theta-prod}.  Since
$-160\equiv1\pmod7$, Lemma \ref{lem:binomial} gives
\begin{equation}\label{eq:P74-diss}
 \sum_{n\geq0}\PP_{7,4}(4n+3)q^n\equiv
 \frac{f_{14}^2}{f_7^2}\,f_1^2f_2^4
 =\frac{f_{14}^2}{f_7^2}\cdot\frac{f_2^5}{f_4^2}\cdot
  \frac{f_1^2f_4^2}{f_2}\pmod7 .
\end{equation}

We now determine which powers of $q$ occur, modulo $7$, in the last two
factors.  By \eqref{eq:w1}, the coefficient of $q^e$ in $f_1^5/f_2^2$ is zero
unless $e=n(3n+1)/2$ for some integer $n$, in which case
$24e+1=(6n+1)^2$.  If $7\mid6n+1$, then the coefficient $6n+1$ vanishes
modulo $7$.  Otherwise $(6n+1)^2\equiv1$, $2$, or $4\pmod7$, and since
$24e+1\equiv3e+1\pmod7$, it follows that $e\equiv0$, $5$, or $1\pmod7$,
respectively.  Replacing $q$ by $q^2$, we see that, modulo $7$,
\begin{equation}\label{eq:class1}
 \text{the series $f_2^5/f_4^2$ contains only terms $q^e$ with
 $e\equiv0,\,2,\,3\pmod7$.}
\end{equation}
Similarly, by \eqref{eq:w2}, the coefficient of $q^e$ in $f_1^2f_4^2/f_2$ is
zero unless $e=3n^2+2n$ for some integer $n$, in which case
$3e+1=(3n+1)^2$.  If $7\mid3n+1$, then the coefficient $3n+1$ vanishes
modulo $7$, and otherwise $e\equiv0$, $5$, or $1\pmod7$ as before.  Thus,
modulo $7$,
\begin{equation}\label{eq:class2}
 \text{the series $f_1^2f_4^2/f_2$ contains only terms $q^e$ with
 $e\equiv0,\,1,\,5\pmod7$.}
\end{equation}
No sum of a residue from \eqref{eq:class1} and a residue from
\eqref{eq:class2} is congruent to $6$ modulo $7$.  Hence, modulo $7$, the
right-hand side of \eqref{eq:P74-diss} contains no terms of the form
$q^{7n+6}$, and so $\PP_{7,4}(4(7n+6)+3)\equiv0\pmod7$ for all $n\geq0$.
\end{proof}

\begin{proof}[Proof of Theorem \ref{thm:mod13}]
By \eqref{eq:A-T} and Lemma \ref{lem:binomial},
\begin{equation}\label{eq:A13}
 \sum_{n\geq0}\A_{13}(n)q^n=\frac{\varphi(-q^{13})}{\varphi(-q)}
 \equiv\varphi(-q)^{12}=\sum_{n\geq0}(-1)^nr_{12}(n)q^n\pmod{13}.
\end{equation}
The analogous congruence $\A_5(n)\equiv(-1)^nr_4(n)\pmod5$ was used by Chern
\cite[Theorem 1]{Chern}, who also noted that the method applies to other
primes $\ell$.
Let $h\geq1$, and let $m$ be a positive odd integer.  Since $\sigma_5$ is
multiplicative and $\sigma_5(2^i)=(32^{i+1}-1)/31$, Lemma
\ref{lem:squares}(b) gives
\begin{equation}\label{eq:Kh}
 r_{12}(2^hm)=K_h\,\sigma_5(m),
\end{equation}
where
\[
 K_h:=\frac{8(32^{h+1}-1)-512(32^{h-1}-1)}{31}
 =\frac{24(21+10\cdot32^h)}{31}.
\]
(For $h=1$, the term $\sigma_5(n/4)$ in Lemma \ref{lem:squares}(b) is zero,
in agreement with the formula for $K_1$.)  Note that $K_h$ is an integer and
that $K_1=264$.  Since $31\equiv5$, $24\equiv11$, $21\equiv8$, and
$32\equiv6$ modulo $13$, and since $5\cdot8\equiv1\pmod{13}$, we have
\begin{equation}\label{eq:Kh13}
 K_h\equiv8\cdot11\,(8+10\cdot6^h)\equiv2+9\cdot6^h\pmod{13}.
\end{equation}

We first prove part (a).  Let $a\geq2$ and put $s:=2^{a-1}$.  By
\eqref{eq:factor}, \eqref{eq:A13}, and Lemma \ref{lem:binomial},
\[
 \sum_{n\geq0}\PP_{13,2s}(n)q^n\equiv
 \frac{f_{4s}^{12}}{f_{2s}^{12}}\,\varphi(-q)^{12}\pmod{13}.
\]
The first factor on the right is a function of $q^{2s}$.  Extracting the
terms of the form $q^{2sn+s}$, dividing by $q^s$, and replacing $q^{2s}$ by
$q$, we deduce from \eqref{eq:A13} and \eqref{eq:Kh} that
\[
 \sum_{n\geq0}\PP_{13,2^a}\bigl(2^{a-1}(2n+1)\bigr)q^n\equiv
 K_{a-1}\,\frac{f_2^{12}}{f_1^{12}}\sum_{n\geq0}\sigma_5(2n+1)q^n
 \pmod{13};
\]
here we used the fact that $s(2n+1)$ is even.  The case $a=2$ of this
congruence reads
\[
 \sum_{n\geq0}\PP_{13,4}(4n+2)q^n\equiv
 K_1\,\frac{f_2^{12}}{f_1^{12}}\sum_{n\geq0}\sigma_5(2n+1)q^n\pmod{13}.
\]
By \eqref{eq:Kh13}, $K_1\equiv4\pmod{13}$, and $4\cdot10\equiv1\pmod{13}$.
Comparing the last two displays, we conclude that, for all $n\geq0$,
\[
 \PP_{13,2^a}\bigl(2^{a-1}(2n+1)\bigr)\equiv
 10\,K_{a-1}\,\PP_{13,4}(4n+2)\pmod{13},
\]
and $10K_{a-1}\equiv20+90\cdot6^{a-1}\equiv7-6^{a-1}\pmod{13}$ by
\eqref{eq:Kh13}.  This proves part (a).

We now prove part (b).  The powers of $6$ modulo $13$ are periodic with
period $12$, and $6^7\equiv7\pmod{13}$.  Thus, if $h\equiv7\pmod{12}$, then
\eqref{eq:Kh13} gives $K_h\equiv2+9\cdot7=65\equiv0\pmod{13}$, and it
follows from \eqref{eq:A13} and \eqref{eq:Kh} that
$\A_{13}(2^h(2n+1))\equiv0\pmod{13}$ for all $n\geq0$.  If
$2^{h+1}\mid\mu$, then the factors multiplying
$\sum_{n\geq0}\A_{13}(n)q^n$ in \eqref{eq:factor} are power series in
$q^{2^{h+1}}$, and Lemma \ref{lem:transfer} with $m=2^{h+1}$ and $r=2^h$
completes the proof.
\end{proof}

\begin{proof}[Proof of Corollary \ref{cor:mod13-54}]
Since $54$ divides $\mu$, the factors multiplying
$\sum_{n\geq0}\A_{13}(n)q^n$ in \eqref{eq:factor} are power series in
$q^{54}$.  By \cite[Theorem 3]{JindalMeher}, we have
$\A_{13}(54n+r)\equiv0\pmod{13}$ for all $n\geq0$ and $r\in\{18,36\}$, and
Lemma \ref{lem:transfer} with $m=54$ completes the proof.
\end{proof}

\section{Concluding remarks}\label{sec:remarks}

We close with several remarks.

First, we comment on the relationship between our results modulo powers of
$2$ and results in the literature.  The proofs of Theorems \ref{thm:mod4}
and \ref{thm:mod8} are based on congruences for the function $\A_\ell(n)$.
In the case $\ell=2$, where $\A_2(n)$ counts overpartitions into odd parts,
these congruences are contained in work of Hirschhorn and Sellers, who
determined $\A_2(n)$ modulo $4$ and characterized the integers $n$ for which
$\A_2(n)\equiv0\pmod8$; see \cite[Theorems 1.1 and 1.2]{HSOdd}.  For
example, Theorem \ref{thm:mod8}(a) with $\ell=2$ contains the congruences
$\A_2(p^2n+pr)\equiv0\pmod8$ for primes $p\equiv5,7\pmod8$ and
$1\leq r\leq p-1$ of \cite[Corollary 2.9]{HSOdd}.  Further congruences
modulo $8$ and $16$ for overpartitions into odd parts were found by Ray and
Barman \cite{RayBarman}.  For general $\ell$, the description of $\A_\ell(n)$
modulo $4$ used in the proof of Theorem \ref{thm:mod4}, namely that for
$n\geq1$ we have $\A_\ell(n)\equiv2\pmod4$ if exactly one of $n$ and $n/\ell$
is a perfect square and $\A_\ell(n)\equiv0\pmod4$ otherwise, can also be
found in \cite{AlanaziMunagiSellers} and \cite[Corollary 1]{AlanaziSaikia}.
Infinite families of congruences modulo $4$, $8$, and $16$ for $\A_4(n)$,
$\A_8(n)$, and $\A_9(n)$ were proved by Barman and Ray
\cite[Theorems 1.4, 1.6, and 1.8]{BarmanRay}, and congruences modulo powers
of $2$ for $\A_{8\ell}(n)$ and $\A_{9\ell}(n)$ were proved by Jindal and Meher
\cite[Theorems 1, 2, and 4]{JindalMeher}.  There is some overlap with
Theorem \ref{thm:mod8}(a): since $\legendre{-8}{p}=\legendre{-2}{p}$, the
case $\ell=8$ of Theorem \ref{thm:mod8}(a) contains the congruences modulo
$4$ and $8$ of \cite[Corollaries 5.2 and 5.3]{BarmanRay}, whereas the
congruences modulo $16$ of \cite[Corollary 5.4]{BarmanRay} for primes
$p\equiv5\pmod8$ are not covered by Theorem \ref{thm:mod8}.

Second, an extensive computer search suggests that the functions
$\PP_{\ell,\mu}(n)$ and $B_{\ell,\mu}(n)$ satisfy many congruences beyond
those proved above.  In particular, for all $n\geq0$, we have
\begin{align}
 \PP_{16,3}(27n+24)&\equiv\PP_{32,3}(81n+40)\equiv0\pmod3,\label{eq:open1}\\
 \PP_{5,3}(9n+7)&\equiv B_{5,3}(9n+5)\equiv B_{5,6}(9n+7)\equiv0\pmod3,
 \label{eq:open2}\\
 \PP_{5,9}(9n+6)&\equiv B_{5,9}(9n+6)\equiv0\pmod3,\label{eq:open3}\\
 B_{7,6}(27n+6)&\equiv B_{11,3}(27n+8)\equiv0\pmod3,\label{eq:open4}\\
 \PP_{5,4}(25n+16)&\equiv0\pmod5,\label{eq:open5}\\
 \PP_{11,4}(88n+79)&\equiv0\pmod{11},\label{eq:open6}\\
 \PP_{13,2}(52n+51)&\equiv\PP_{13,4}(104n+102)\equiv0\pmod{13},
 \label{eq:open7}\\
 B_{5,2}(125n+r)&\equiv0\pmod{25}\qquad\text{for }r\in\{92,117\},
 \label{eq:open8}\\
 \PP_{7,4}(196n+195)&\equiv\PP_{7,4}(392n+97)\equiv0\pmod{49},
 \label{eq:open9}\\
 \PP_{13,2}(676n+675)&\equiv0\pmod{169}.\label{eq:open10}
\end{align}
Each of the congruences \eqref{eq:open1}--\eqref{eq:open10} can be
established in an automatic way, by a finite computation, using the
algorithmic approach of Radu \cite{Radu2009} in the form of the criterion of
Radu and Sellers \cite[Lemma 2.4]{RaduSellers}.  We have not been able to
find elementary proofs, and we believe that such proofs would be very
interesting.  We mention three observations which may be helpful in this
regard.  Numerical evidence suggests that
\begin{align*}
 \sum_{n\geq0}\PP_{5,4}(5n+1)q^n&\equiv2\,\frac{f_1^4f_4^2}{f_2^2}\pmod5,\\
 \sum_{n\geq0}B_{11,3}(9n+8)q^n&\equiv2q^2\,\frac{f_{33}f_{66}}{f_{11}f_{22}}
 \pmod3,\\
 \sum_{n\geq0}\PP_{32,3}(27n+13)q^n&\equiv
 \frac{f_{12}f_{18}}{f_2f_3f_4f_6}\pmod3 .
\end{align*}
Each of these three congruences would imply the corresponding congruence
in \eqref{eq:open5}, \eqref{eq:open4}, or \eqref{eq:open1} by arguments
similar to those of Sections \ref{sec:three}--\ref{sec:seven}.  For
instance, since
$f_1^4f_4^2/f_2^2=\varphi(-q)\cdot f_1^2f_4^2/f_2$, the first of them would
imply \eqref{eq:open5} by an argument based on \eqref{eq:w2}, as in the
proof of Theorem \ref{thm:mod7}.  The other two would follow from
\eqref{eq:f1f2-3diss}.  Indeed, write \eqref{eq:f1f2-3diss} as
$f_1f_2=X_0+X_1+X_2$, where $X_0=f_6f_9^4/(f_3f_{18}^2)$,
$X_1=-qf_9f_{18}$, and $X_2=-2q^2f_3f_{18}^4/(f_6f_9^2)$.  The terms of
$(f_1f_2)^2$ of the form $q^{3n+2}$ are
\[
 X_1^2+2X_0X_2=q^2f_9^2f_{18}^2-4q^2f_9^2f_{18}^2=-3q^2f_9^2f_{18}^2,
\]
so that, modulo $3$, the series $(f_1f_2)^2$ contains no terms of the form
$q^{3n+2}$.  Now $f_3f_6/(f_1f_2)\equiv(f_1f_2)^2\pmod3$, so the second
congruence above would give
$\sum_{n\geq0}B_{11,3}(9n+8)q^n\equiv2q^2F(q^{11})\pmod3$ with
$F(q)\equiv(f_1f_2)^2\pmod3$.  The coefficient of $q^{3n}$ on the right is
$2$ times the coefficient of $q^k$ in $F(q)$, where $11k+2=3n$, and then
$k\equiv2\pmod3$; hence $B_{11,3}(27n+8)\equiv0\pmod3$, which is the second
congruence in \eqref{eq:open4}.  Similarly, since $(f_2f_4)^3\equiv f_6f_{12}\pmod3$, the
third congruence above would give
\[
 \sum_{n\geq0}\PP_{32,3}(27n+13)q^n\equiv
 \frac{f_{18}}{f_3f_6^2}\,(f_2f_4)^2\pmod3 .
\]
Here $f_{18}/(f_3f_6^2)$ is a power series in $q^3$, and $(f_2f_4)^2$ is
$(f_1f_2)^2$ with $q$ replaced by $q^2$, so that, modulo $3$, it contains no
terms $q^{2e}$ with $e\equiv2\pmod3$, that is, no terms of the form
$q^{3n+1}$.  This would give
$\PP_{32,3}(27(3n+1)+13)=\PP_{32,3}(81n+40)\equiv0\pmod3$, which is the
second congruence in \eqref{eq:open1}.

We also note that, by Theorem \ref{thm:mod13}(a), the second congruence in
\eqref{eq:open7} is equivalent to the statement that
\[
 \PP_{13,2^a}\bigl(2^{a-1}(52n+51)\bigr)\equiv0\pmod{13}
\]
for all $n\geq0$ and all $a\geq2$.  Indeed, if $a\not\equiv8\pmod{12}$, then
$7-6^{a-1}\not\equiv0\pmod{13}$, and Theorem \ref{thm:mod13}(a) shows that
the displayed congruence is equivalent to
$\PP_{13,4}(104n+102)\equiv0\pmod{13}$; if $a\equiv8\pmod{12}$, then the
displayed congruence holds unconditionally, by Theorem \ref{thm:mod13}(b)
with $h=a-1$ and $\mu=2^a$.

Third, the congruences \eqref{eq:open7}, \eqref{eq:open9}, and
\eqref{eq:open10} appear to be the first cases of families of congruences
modulo powers of $13$ and $7$.

\begin{conjecture}\label{conj:13}
For all $k\geq1$ and all $n\geq0$, we have
\[
 \PP_{13,2}\bigl(4\cdot13^k(n+1)-1\bigr)\equiv0\pmod{13^k}.
\]
\end{conjecture}

The cases $k=1$ and $k=2$ of Conjecture \ref{conj:13} are the first
congruence in \eqref{eq:open7} and the congruence \eqref{eq:open10},
respectively.  We have verified Conjecture \ref{conj:13} numerically for
$0\leq n\leq149$ when $k=3$, for $0\leq n\leq24$ when $k=4$, and for
$n\in\{0,1\}$ when $k=5$.

The situation for the prime $7$ is different.  The analogous congruence
$\PP_{7,4}(4\cdot7^k(n+1)-1)\equiv0\pmod{7^k}$ holds for $k=1$ by Theorem
\ref{thm:mod7} and for $k=2$ by \eqref{eq:open9}, but it fails for $k=3$,
since $\PP_{7,4}(1371)\equiv196\pmod{343}$.  Our computations suggest the
following weaker statement.

\begin{conjecture}\label{conj:7}
For all $k\geq1$ and all $n\geq0$, we have
\[
 \PP_{7,4}\bigl(4\cdot7^k(n+1)-1\bigr)\equiv0
 \pmod{7^{\,1+\lfloor k/2\rfloor}}.
\]
\end{conjecture}

For $k=3$, $4$, $5$, and $6$, we have verified Conjecture \ref{conj:7}
numerically for the first $160$, $100$, $25$, and $5$ values of $n$,
respectively.

\subsection*{Declarations}

\begin{enumerate}
\item The authors declare no conflicts of interest.
    \item The authors have no relevant financial or non-financial interests to disclose.
    \item There are no datasets associated with this study.
\end{enumerate}

\end{document}